\documentclass[11pt]{article}

\usepackage[margin=1in]{geometry}
\usepackage[utf8]{inputenc}
\usepackage[T1]{fontenc}
\usepackage{lmodern}
\usepackage{microtype}
\usepackage{amsmath,amssymb,amsthm,mathtools}
\usepackage{booktabs,multirow,array,makecell}
\usepackage{graphicx}
\usepackage{xcolor}
\usepackage[font=small,labelfont=bf]{caption}
\usepackage[numbers,sort&compress]{natbib}
\usepackage[colorlinks=true,linkcolor=blue!55!black,citecolor=blue!55!black,urlcolor=blue!55!black]{hyperref}

\hypersetup{
  pdftitle={Spherical Mobius-Poisson Density Networks: Native Probability-Density Representations, Hyperbolic Group Evolution, and Multi-Sphere Factorization},
  pdfauthor={Huazhen Ding and Ben Niu}
}

\newtheorem{proposition}{Proposition}

\DeclareMathOperator{\diver}{div}
\DeclareMathOperator{\softplus}{softplus}
\DeclareMathOperator{\artanh}{artanh}
\DeclareMathOperator{\concat}{concat}
\DeclareMathOperator{\LN}{LN}
\DeclareMathOperator{\Norm}{Norm}

\title{\textbf{Spherical M{\"o}bius--Poisson Density Networks:\\Native Probability-Density Representations,\\Hyperbolic Group Evolution, and Multi-Sphere Factorization}}

\author{
  \begin{minipage}{0.95\textwidth}
    \centering
    Huazhen Ding \qquad Ben Niu\textsuperscript{*} \\[5pt]
    {\small Department of Mathematics, Harbin Institute of Technology, Weihai, Shandong 264209, China \\
    Harbin Institute of Technology (Weihai) Qingdao Innovation and Development Base, Qingdao, Shandong 266109, China \\
    \texttt{24S030014@stu.hit.edu.cn}, \quad \textsuperscript{*}\texttt{niu@hit.edu.cn} (Corresponding author)}
  \end{minipage}
}

\date{}

\begin{document}

\maketitle
\vspace{-1.2em}

\begin{abstract}
Standard autoregressive sequence models such as the Transformer represent hidden states as unbounded Euclidean point vectors whose norms carry no explicit probability-concentration semantics; contextual uncertainty is usually estimated indirectly from output Softmax entropy or external probes. Building on the M{\"o}bius group reduction of coupled spherical Kuramoto oscillators, we introduce the Spherical M{\"o}bius--Poisson Density Network (\textbf{MobiusPDN}), a sequence architecture that operates end-to-end in a multi-sphere probability-density space without Euclidean vector residuals or linear classification heads. Tokens are initialized directly as hyperbolic Poisson kernel densities on a product of spheres. Hidden states evolve inside the bounded product of open unit balls $(\mathbb{B}^d)^M$, where each ball parameter $a_m \in \mathbb{B}^d$ encodes a semantic direction $a_m / \|a_m\|_2$ and a radial concentration $r_m = \|a_m\|_2 \in (0,1)$. Each layer forms driving fields from analytic density barycenters and concentrations, updates states through an open-ball-preserving M{\"o}bius group step combined with a globally shared rotation $W \in \mathfrak{so}(d)$, and scores vocabulary prototypes directly via hyperbolic Poisson log-kernels.

We evaluate MobiusPDN on five benchmarks under a strict parameter-matched protocol ($N_{\mathrm{MobiusPDN}} \le N_{\mathrm{TF}}$). On two statistical inference benchmarks with closed-form exact Bayes posteriors, parameter-matched RoPE Transformers stall at the marginal prior plateau across all seeds (test KL $0.796$ and $1.827$, with residual norms drifting to $25$--$400$), whereas multi-sphere MobiusPDN converges reliably across all seeds (lowest test KL $0.020$ and $0.026$; default 4-sphere $(S^{31})^4$ achieves $0.026$ and $0.031$). Within the same spherical density framework, ablations show that fixing the radius ($r \equiv 0.50$) still solves the low-vocabulary changepoint task ($V=32$) but fails completely on high-noise conflict recall ($V=145$), isolating the causal role of radial concentration, while also contrasting strict residual-free M{\"o}bius group evolution against a faster first-order pullback approximation. Without external classifiers, the native ball radius separates conflicting from consistent contexts on observed queries (AUROC $0.857$ for $(S^{31})^4$, above its own output entropy at $0.761$; $0.968$ for $(S^{127})^1$, versus $0.472$ for Transformer hidden norms). A 7-point manifold sweep from $S^{127}$ to $S^1$ demonstrates near-100\% population utilization, distributed fault tolerance under masking, and consistent geometric scaling laws across statistical inference and language modeling. On public benchmarks, the base spherical M{\"o}bius density ($W=0$) outperforms matched baselines on MAD fuzzy recall (test NLL $0.132$ vs.\ $0.416$) and TinyStories 0.9M (test PPL $18.73$ vs.\ $19.23$ for a tied RoPE Transformer), whereas on large-vocabulary WikiText-103 (3.36M, 15M tokens) unified MobiusPDN still trails the matched RoPE Transformer ($80.90$--$82.28$ vs.\ $68.57$ PPL), demarcating both its strengths and its current limits.
\end{abstract}

\noindent\textbf{Keywords:} spherical Kuramoto model, hyperbolic Poisson kernel, M{\"o}bius group reduction, probability-density representation, multi-sphere factorization, uncertainty geometry.

\medskip
\noindent\textbf{Code availability:} Source code and evaluation scripts will be released publicly in a forthcoming revision.

\section{Introduction}

Modern autoregressive sequence models are built almost universally around Euclidean point-vector representations. In a standard Transformer~\cite{vaswani2017attention}, discrete tokens are mapped into $\mathbb{R}^D$, transformed by residual additions $h^{(\ell+1)} = h^{(\ell)} + f_\theta(h^{(\ell)})$, and projected to next-token logits via linear inner products and Softmax. Although this paradigm scales effectively in natural language modeling, Euclidean point vectors differ from explicit probability distributions in two structural respects. First, residual streams live in an unbounded space where the vector norm $\|h\|_2$ acts as an unconstrained feature scale rather than a bounded concentration parameter; repeated layer normalizations further decouple norm magnitude from epistemic uncertainty. Second, contextual ambiguity or conflicting evidence is ordinarily read out only at the final Softmax distribution or via auxiliary classifiers trained on hidden activations, rather than being encoded directly in the state geometry itself.

Low-dimensional reduction theory for coupled oscillators on high-dimensional spheres offers a state space with intrinsic probabilistic semantics. For generalized Kuramoto oscillators on the unit sphere $S^{d-1} \subset \mathbb{R}^d$ driven by a shared rotation and a population-level driving field, Lipton, Mirollo, and Strogatz~\cite{lipton2021kuramoto} proved that the microscopic flow is generated by orientation-preserving M{\"o}bius transformations of the open unit ball $\mathbb{B}^d$. Consequently, the family of spherical hyperbolic Poisson kernel densities $\mathcal{P}_d = \{P_{\mathrm{hyp}}(\cdot; a) : a \in \mathbb{B}^d\}$~\cite{stoll2016harmonic} forms an exact finite-dimensional invariant manifold: the direction $a / \|a\|_2$ specifies the density center on $S^{d-1}$, while the radius $r = \|a\|_2 \in (0,1)$ monotonically measures concentration. Recent bifurcation analysis of conformist--contrarian populations with phase lag on the two-sphere $S^2$ ($d=3$)~\cite{ding2026bifurcation} further illustrates the analytical expressivity of this reduction in multi-population dynamics. This raises a concrete architectural question: can products of spherical hyperbolic Poisson densities serve as the native hidden states of an autoregressive sequence model without Euclidean vector residuals or linear classification layers, and under strict parameter matching, where does such a model improve upon or fall short of a tuned RoPE Transformer?

\begin{figure}[t]
  \centering
  \includegraphics[width=\textwidth]{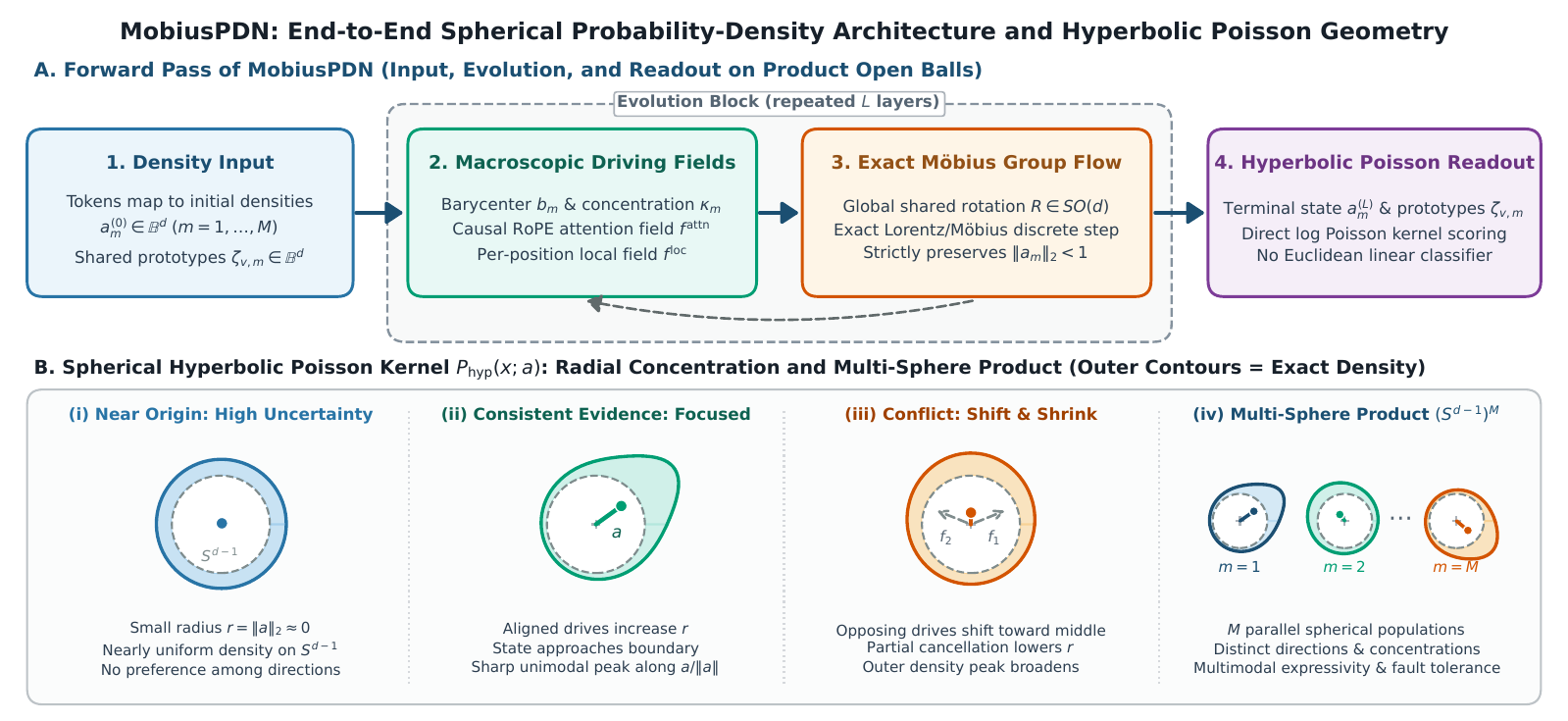}
  \caption{Architecture and spherical density geometry of MobiusPDN. \textbf{(A)} Four-stage end-to-end forward pass on the product of open balls $(\mathbb{B}^d)^M$, with Stages 2--3 repeated for $L$ layers. \textbf{(B)} Exact polar contours of the spherical hyperbolic Poisson density $P_{\mathrm{hyp}}(x; a)$ near the origin, under consistent driving fields, under conflicting drives (angular shift plus radial contraction), and across $M$ parallel spherical populations.}
  \label{fig:arch}
\end{figure}

To investigate this question, we formulate the Spherical M{\"o}bius--Poisson Density Network (\textbf{MobiusPDN}), unifying input encoding, layer evolution, and vocabulary readout inside a multi-sphere probability-density space (Figure~\ref{fig:arch}A):
\begin{enumerate}
  \item Input tokens are parameterized directly as initial hyperbolic Poisson densities in the open unit ball, sharing a single spherical prototype space with the output layer.
  \item Hidden states remain strictly inside the bounded product of open balls $(\mathbb{B}^d)^M$ across all layers via an exact open-ball-preserving M{\"o}bius group update and a globally shared antisymmetric rotation $W \in \mathfrak{so}(d)$.
  \item Layer-wise driving fields are constructed from analytic density barycenters and concentrations, using orthogonal spherical rotations (RoPE) to represent token order in cross-position coupling.
  \item Output logits are computed directly from the hyperbolic Poisson log-kernel between terminal states and shared vocabulary prototypes, with no Euclidean linear classifier or tangent-space projection.
\end{enumerate}

Our work centers on this single architecture and makes four contributions:
\begin{itemize}
  \item \textbf{Architecture and numerical stability.} We discretize the continuous spherical oscillator reduction into an exact open-ball-preserving M{\"o}bius group update with shared rotation $W \in \mathfrak{so}(d)$, paired with a cancellation-free log-margin parameterization and analytic barycenter evaluation for any ambient dimension $d \ge 2$.
  \item \textbf{Exact-Bayes statistical inference and mechanism ablations.} On two non-saturating Bayesian inference tasks, multi-sphere MobiusPDN converges across all seeds with fewer parameters than a RoPE Transformer that stalls at the marginal plateau (reducing test KL from $0.796$ and $1.827$ down to $0.020$ and $0.026$; default $(S^{31})^4$ reaches $0.026$ and $0.031$). Controlled ablations separate bounded spherical geometry from radial concentration, quantify the trade-off between exact M{\"o}bius group closure and a faster first-order pullback approximation ($\approx 1.6\times$ throughput), and show that the native ball radius directly distinguishes conflicting from consistent contexts more accurately than the model's own output entropy.
  \item \textbf{Multi-sphere product factorization spectrum.} Under a fixed parameter cap, a 7-point sweep from $(S^{127})^1$ to $(S^1)^{64}$ (including the physical two-sphere $(S^2)^{40}$) maps how task structure interacts with sphere dimension, documents $99\%$--$100\%$ population utilization and distributed fault tolerance under masking, and identifies two monotonic geometric scaling laws shared across statistical inference and natural language modeling.
  \item \textbf{Public memory and language modeling boundaries.} Across MAD associative recall, TinyStories (0.9M, early base $W=0$ variant), and WikiText-103 (3.36M), the spherical density architecture improves over matched Transformer baselines on fuzzy recall and small-scale story modeling, while clearly trailing the matched RoPE Transformer in endpoint perplexity and large-vocabulary throughput on WikiText-103.
\end{itemize}

\section{Method: Spherical M{\"o}bius--Poisson Density Network}

\subsection{Spherical Oscillator Dynamics and Hyperbolic Poisson Reduction}

Let $d \ge 2$ denote the ambient dimension, $S^{d-1} \subset \mathbb{R}^d$ the unit sphere, and $\mathbb{B}^d = \{a \in \mathbb{R}^d : \|a\|_2 < 1\}$ the open unit ball. Consider $M$ coupled populations of oscillators on $S^{d-1}$ that share a single antisymmetric rotation matrix $W \in \mathfrak{so}(d)$ ($W^\top = -W$). Within population $m \in \{1,\dots,M\}$ at sequence position $p$, every microscopic oscillator $x_{p,m,j} \in S^{d-1}$ is driven by a common field $f_{p,m} \in \mathbb{R}^d$ according to~\cite{lipton2021kuramoto,ding2026bifurcation}:
\begin{equation}
  \dot{x}_{p,m,j} = W x_{p,m,j} + f_{p,m} - \langle x_{p,m,j}, f_{p,m} \rangle x_{p,m,j}, \qquad x_{p,m,j} \in S^{d-1}.
  \label{eq:micro_ode}
\end{equation}
Because $W^\top = -W$, one has $\frac{\mathrm{d}}{\mathrm{d}t}\|x\|^2 = 2\langle x, f \rangle (1 - \|x\|^2)$, so $S^{d-1}$ is strictly invariant. In the continuum limit, the population density $\rho_{p,m}(t,x)$ satisfies the spherical continuity equation $\partial_t \rho_{p,m} + \diver_{S^{d-1}}(\rho_{p,m} v_{p,m}) = 0$. Define the hyperbolic Poisson kernel density family parameterized by $a \in \mathbb{B}^d$~\cite{lipton2021kuramoto,stoll2016harmonic}:
\begin{equation}
  P_{\mathrm{hyp}}(x; a) = \frac{1}{|S^{d-1}|} \left( \frac{1 - \|a\|^2}{\|x - a\|^2} \right)^{d-1}, \qquad a \in \mathbb{B}^d,\; x \in S^{d-1}.
  \label{eq:poisson_kernel}
\end{equation}
Here $a=0$ gives the uniform distribution on $S^{d-1}$; for $a \ne 0$, the unit vector $a/\|a\|$ points to the mode on $S^{d-1}$ while the radius $r = \|a\| \in (0,1)$ monotonically controls sharpness, collapsing to a Dirac mass at $a/r$ as $r \to 1^-$.

\begin{proposition}[Finite-dimensional closure and open-ball invariance~\cite{lipton2021kuramoto}]
\label{prop:closure}
Assume all populations share $W \in \mathfrak{so}(d)$, each population receives a bounded continuous driving field $f_{p,m}(t)$, and initial densities lie in $\mathcal{P}_d$, i.e., $\rho_{p,m}(0,x) = P_{\mathrm{hyp}}(x; a_{p,m}^{(0)})$. Then for every finite $t \in [0,T]$, the solution remains in $\mathcal{P}_d$ with $\rho_{p,m}(t,x) = P_{\mathrm{hyp}}(x; a_{p,m}(t))$, where $a_{p,m}(t)$ satisfies the closed ODE
\begin{equation}
  \frac{\mathrm{d} a_{p,m}}{\mathrm{d} t} = W a_{p,m} + \frac{1 + \|a_{p,m}\|^2}{2} f_{p,m} - \langle a_{p,m}, f_{p,m} \rangle a_{p,m}, \qquad a_{p,m}(0) = a_{p,m}^{(0)} \in \mathbb{B}^d.
  \label{eq:macro_ode}
\end{equation}
Moreover, the boundary margin $q_{p,m}(t) = 1 - \|a_{p,m}(t)\|^2$ obeys $\dot{q} = -q \langle a, f \rangle$, hence $q(t) = q(0)\exp\bigl(-\int_0^t \langle a(s), f(s) \rangle \,\mathrm{d}s\bigr) > 0$, guaranteeing $a_{p,m}(t) \in \mathbb{B}^d$ for all finite $t$.
\end{proposition}

\subsection{Analytic Barycenters Across Arbitrary Sphere Dimensions}

By rotational symmetry, the first spherical moment (analytic barycenter or order parameter) of $P_{\mathrm{hyp}}(\cdot; a)$ is collinear with $a$~\cite{lipton2021kuramoto}:
\begin{equation}
  b_{p,m} = \int_{S^{d-1}} x \, P_{\mathrm{hyp}}(x; a_{p,m}) \, \mathrm{d}\sigma(x) = \mu_{d-1}(\|a_{p,m}\|) \, a_{p,m},
  \label{eq:barycenter}
\end{equation}
where the scalar multiplier is given by the Gauss hypergeometric function
\begin{equation}
  \mu_{d-1}(r) = \frac{2(d-1)}{d} \, {}_2F_1\!\left(1,\, 1 - \frac{d}{2};\, 1 + \frac{d}{2};\, r^2\right), \qquad 0 \le r < 1.
  \label{eq:mu_hypergeom}
\end{equation}
For any even ambient dimension $d \in \{2, 4, 8, 16, 32, 128\}$, the second parameter $1 - d/2$ is a non-positive integer, so Eq.~\eqref{eq:mu_hypergeom} truncates to an exact polynomial of degree $d/2 - 1$ in $r^2$ (for the circle $S^1$ at $d=2$, $\mu_1(r) \equiv 1$ and $b = a$), evaluated directly via Horner's scheme. For odd dimensions such as the three-dimensional sphere $S^2$ ($d=3$), Eq.~\eqref{eq:mu_hypergeom} reduces to an elementary closed form involving $\artanh r$; its singularity-free piecewise evaluation and high-precision quadrature verification are given in Appendix~\ref{app:numerical}.

\subsection{End-to-End Four-Stage Forward Architecture}

Given a discrete token sequence $(s_1, \dots, s_P)$ of length $P$ with $s_p \in \{1, \dots, V\}$, fixed total representation width $D = M \cdot d$ ($M$ spherical populations of ambient dimension $d$ per position), and depth $L$, MobiusPDN executes four stages.

\paragraph{(1) Spherical density initialization and shared prototypes.}
Each vocabulary token $v \in \{1,\dots,V\}$ and population $m \in \{1,\dots,M\}$ is assigned an unconstrained parameter $u_{v,m} \in \mathbb{R}^d$, initialized from $\mathcal{N}(0, 0.85^2/d)$ so that initial Euclidean norms are independent of $d$. A smooth radial map projects $u_{v,m}$ into $\mathbb{B}^d$ to form spherical prototypes $\zeta_{v,m}$. Input states apply a learnable Sigmoid contraction $\alpha_m = \sigma(\tilde{\alpha}_m) \in (0,1)$ to keep initial densities away from the boundary:
\begin{equation}
  \zeta_{v,m} = \frac{u_{v,m}}{\sqrt{1 + \|u_{v,m}\|^2}} \in \mathbb{B}^d, \qquad
  a_{p,m}^{(0)} = (1 - \varepsilon)\,\alpha_m\,\zeta_{s_p,m}, \qquad
  \kappa_{p,m}^{(0)} = -\log\!\left(1 - \|a_{p,m}^{(0)}\|^2\right),
  \label{eq:init}
\end{equation}
where $\varepsilon > 0$ is a small fixed boundary margin ($0.02$ or $0.05$ in our experiments) and $\kappa_{p,m} = -\log(1 - \|a_{p,m}\|^2) \ge 0$ is the hyperbolic concentration potential. Input initialization and output readout share the same prototype parameters $\zeta_{v,m}$, tying parameter count and placing input and output densities in one shared hyperbolic ball space.

\paragraph{(2) Macroscopic statistics and driving fields.}
Proposition~\ref{prop:closure} allows driving fields to depend on any macroscopic population statistics. At each sub-step, we recover $r^2 = 1 - e^{-\kappa}$, compute analytic barycenters $b_{p,m} = \mu_{d-1}(r)\,a_{p,m}$ via Eq.~\eqref{eq:barycenter}, normalize the concatenated barycenters with $\LN_D$ to stabilize feature scale, and modulate each population by a positive concentration-dependent gain $\gamma_{p,m}$:
\begin{equation}
  \tilde{b}_p = \LN_D\!\bigl(\concat_m b_{p,m}\bigr), \qquad
  \gamma_{p,m} = 1 + \tanh\!\Bigl(G_\kappa\,\Norm_M(\kappa_p) + c_\kappa\Bigr)_m, \qquad
  \phi_{p,m} = \gamma_{p,m}\,\tilde{b}_{p,m},
  \label{eq:field_input}
\end{equation}
where $G_\kappa \in \mathbb{R}^{M \times M}$ and $c_\kappa \in \mathbb{R}^M$ are zero-initialized so $\gamma_{p,m} \equiv 1$ at initialization (see Appendix~\ref{app:impl} for the $M=1$ case). Following standard sequence-block factorization, causal multi-head RoPE self-attention and a two-layer GELU feed-forward network take $\phi$ as input in their respective sub-steps and emit the cross-position driving field $f_{p,m}^{\mathrm{attn}}$ and local driving field $f_{p,m}^{\mathrm{loc}}$. Here, $\LN_D$ acts solely on the driving-field input $\phi$ and never alters or renormalizes the density state $(a_{p,m}, \kappa_{p,m})$.

\paragraph{(3) Shared rotation and open-ball-preserving M{\"o}bius group evolution.}
Each layer performs two operator-split sub-steps of Eq.~\eqref{eq:macro_ode} with fixed step size $h > 0$: one for attention coupling and one for local coupling. Each sub-step first applies a shared orthogonal rotation generated by the Cayley transform,
\[
  R = \left(I - \frac{h}{2}W\right)^{-1}\left(I + \frac{h}{2}W\right) \in SO(d), \qquad W^\top = -W,
\]
adding only $d(d-1)/2$ global parameters and preserving both $\|Ra\|_2 = \|a\|_2$ and $\kappa$. Using the rotated state, the sub-step computes the effective driving field $\tilde{f}_{p,m} = \beta_m f_{p,m}$ (with learnable per-population step scales $\beta_m > 0$) and integrates Eq.~\eqref{eq:macro_ode} exactly under piecewise-constant $\tilde{f}_{p,m}$. Under the hyperboloid lift $y(a) = \bigl(\frac{2a}{1-\|a\|^2},\,\frac{1+\|a\|^2}{1-\|a\|^2}\bigr)^\top \in \mathbb{H}^d \subset \mathbb{R}^{d+1}$, this exact flow is a linear Lorentz pushforward, guaranteeing $\|a'\|_2 < 1$ mathematically without clipping. To avoid floating-point cancellation in $1 - \|a\|^2$ as $\|a\| \to 1^-$, we propagate the joint coordinates $(a, \kappa)$ using the exact cancellation-free update derived in Appendix~\ref{app:impl}. A mild prior regularizer $\mathcal{L}_{\mathrm{prior}} = \lambda_{\mathrm{prior}}\,\overline{\kappa}$ (averaged over sub-steps, populations, and valid positions) discourages premature boundary collapse early in training.

\paragraph{(4) Hyperbolic Poisson log-kernel readout.}
Given terminal states $(a_{p,m}^{(L)}, \kappa_{p,m}^{(L)})$, MobiusPDN computes vocabulary logits directly as a statically weighted sum of hyperbolic Poisson log-kernels against the shared prototypes $\zeta_{v,m} \in \mathbb{B}^d$:
\begin{align}
  \ell_{p,v}
  &= b_v + \sum_{m=1}^{M} w_m \log\!\left( \frac{1 - \|a_{p,m}^{(L)}\|_2^2}{q_{a,p,m}\, q_{z,v,m} + \|a_{p,m}^{(L)} - \zeta_{v,m}\|_2^2} \right) \nonumber\\
  &= b_v + \sum_{m=1}^{M} w_m \left[ -\kappa_{p,m}^{(L)} - \log\!\left( q_{a,p,m}\, q_{z,v,m} + \|a_{p,m}^{(L)} - \zeta_{v,m}\|_2^2 \right) \right],
  \label{eq:readout}
\end{align}
where $b_v \in \mathbb{R}$ is a learnable token bias, $q_{a,p,m} = e^{-\kappa_{p,m}^{(L)}}$, $q_{z,v,m} = 1 - \|\zeta_{v,m}\|_2^2 = (1 + \|u_{v,m}\|^2)^{-1}$, and $w_m = \frac{3\sqrt{d/4}}{\sqrt{M}}\,\softplus_1(\tilde{w}_m) > 0$ are static positive weights shared across positions, with $\softplus_1(z) = \log\bigl(1 + (e - 1)e^z\bigr)$ so $\softplus_1(0)=1$ and $\sum_m w_m \propto \sqrt{D}$ across manifold factorizations. As $\zeta \to S^{d-1}$ ($q_z \to 0$), each term recovers the exact hyperbolic Poisson log-kernel $\log\frac{1-\|a\|^2}{\|a-\zeta\|^2}$ from Eq.~\eqref{eq:poisson_kernel}; for interior prototypes $\zeta \in \mathbb{B}^d$, the denominator expands to $1 - 2\langle a, \zeta\rangle + \|a\|^2\|\zeta\|^2 > 0$, remaining smooth and finite everywhere on $\mathbb{B}^d \times \mathbb{B}^d$. Chunked memory-efficient evaluation for large vocabularies is described in Appendix~\ref{app:impl}.

\subsection{Cross-Manifold Optimization Scale Invariance}

When holding total width $D = M \cdot d$ fixed across different sphere dimensions $d$, initializing $u_{v,m,i} \sim \mathcal{N}(0, 0.85^2/d)$ yields $\|u_{v,m}\|_2 \approx 0.85$ independent of $d$. Under AdamW, however, per-coordinate gradient normalization produces coordinate updates of size $\approx \eta_p$, giving a $d$-dimensional Euclidean step $\|\Delta u_{v,m}\|_2 \approx \sqrt{d}\,\eta_p$ whose relative magnitude grows as $\sqrt{d}\,\eta_p / 0.85$. Setting the prototype learning-rate multiplier to $\eta_p / \eta_{\mathrm{base}} \propto 1/\sqrt{d}$ keeps the dimensionless geometric step size on $\mathbb{B}^d$ uniform across every manifold from $S^{127}$ to $S^1$.

\section{Experimental Design and Evaluation Protocol}

All experiments center on the unified architecture \textbf{MobiusPDN}. Our primary baseline is a Pre-LN Transformer with identical total width $D$, depth $L$, head count, Q/K-only RoPE, tied token embeddings, and $4D$ feed-forward hidden width (referred to as \textbf{RoPE Transformer}; on the public MAD recall benchmark we follow the official Zoology parameter-matched Transformer protocol). On every benchmark we adjust the MobiusPDN feed-forward width slightly so that $N_{\mathrm{MobiusPDN}} \le N_{\mathrm{TF}}$ holds strictly, removing any parameter-count advantage.

To isolate the causal role of individual geometric components, we run three single-component ablations on the default 4-sphere configuration $(S^{31})^4$:
\begin{enumerate}
  \item \texttt{w/o shared rotation W}: sets $W = 0$ to isolate the effect of shared rotational dynamics.
  \item \texttt{Flat-ball pullback approx.}: keeps the exact same spherical density representation, analytic barycenters, and pure hyperbolic Poisson readout, but replaces the M{\"o}bius group update with the first-order origin-matched pullback step $z' = a e^{\kappa/2} + \frac{h}{2}\tilde{f}$, $a' = z'/\sqrt{1+\|z'\|^2}$ (which adds a Euclidean residual pathway in pullback coordinates $z = a/\sqrt{1-\|a\|^2}$).
  \item \texttt{Fixed radius ($r \equiv 0.50$)}: freezes all state radii at $0.50$, keeping only directional spherical evolution and hyperbolic Poisson readout (with initial readout weights calibrated to match initial cross-entropy), separating bounded spherical geometry from the radial concentration degree of freedom.
\end{enumerate}

All runs execute in standard FP32 on a single NVIDIA T4 GPU with identical data splits and token streams across compared models. On the two Bayesian statistical inference benchmarks, each model independently selects its learning rate over the same grid $\{5\times 10^{-4}, 10^{-3}, 2\times 10^{-3}\}$ using full-convergence Warmup--Stable--Decay (WSD) schedules, followed by a single blind test pass over three fixed seeds (2026, 2027, 2028) covering test metrics, zero-shot OOD generalization, and position-deconfounded radial audits.

\section{Statistical Inference Benchmarks, Mechanism Ablations, and Radial Geometry}

Before examining each benchmark in detail, Table~\ref{tab:overview} summarizes test performance across all five tasks to give a complete view of both strengths and limitations.

\begin{table}[t]
\centering
\caption{Overview of test results across all five benchmarks under strict parameter matching ($N_{\mathrm{MobiusPDN}} \le N_{\mathrm{TF}}$). Exact Bayes reference values are reported where analytical posteriors exist.}
\label{tab:overview}
\resizebox{\textwidth}{!}{%
\begin{tabular}{@{}lccccl@{}}
\toprule
Benchmark (scale \& protocol) & Metric & Exact Bayes & Matched Transformer & \textbf{MobiusPDN (ours)} & Summary vs.\ baseline \\
\midrule
\makecell[l]{\textbf{Changepoint Bayes} \texttt{dyn\_bayes\_16}\\(0.80M, 3 seeds, 4,500 steps)} & \makecell{TEST KL ($\downarrow$)\\TEST Top-1 ($\uparrow$)} & \makecell{0.0000\\55.74\%} & \makecell{0.7955 $\pm$ 0.0655 (0/3)\\23.52 $\pm$ 3.83\%} & \makecell{\textbf{0.0263} $(S^{31})^4$ / \textbf{0.0199} $(S^1)^{64}$\\\textbf{54.98\%} / \textbf{55.20\%}} & \makecell[l]{3/3 converged; near exact\\posterior lower bound} \\
\addlinespace[4pt]
\makecell[l]{\textbf{Noisy Conflict Recall} \texttt{noisy\_fuzzy\_recall}\\(0.81M, 3 seeds, 5,000 steps)} & \makecell{TEST KL ($\downarrow$)\\TEST Top-1 ($\uparrow$)\\Conflict AUROC($-r$)} & \makecell{0.0000\\67.62\%\\---} & \makecell{1.8274 $\pm$ 0.0003 (0/3)\\11.80 $\pm$ 0.04\%\\0.4723 $\pm$ 0.0050 ($\|h\|_2$)} & \makecell{\textbf{0.0311} $(S^{31})^4$ / \textbf{0.0258} $(S^3)^{32}$\\\textbf{67.64\%} / \textbf{67.72\%}\\\textbf{0.8565} / \textbf{0.8371}} & \makecell[l]{3/3 converged; matches Bayes\\Top-1; $(S^{127})^1$ $-r$ hits 0.9675} \\
\addlinespace[4pt]
\makecell[l]{\textbf{MAD Fuzzy Recall} \texttt{fuzzy}\\(251k, 3 seeds, 5,000 held-out)} & \makecell{TEST NLL ($\downarrow$)\\Solvable Acc.\ ($\uparrow$)} & --- & \makecell{0.4161 $\pm$ 0.0154 (Zoology)\\97.92 $\pm$ 0.39\%} & \makecell{\textbf{0.1318 $\pm$ 0.0119}$^\dagger$\\\textbf{99.44 $\pm$ 0.19\%}} & \makecell[l]{NLL 0.416 $\to$ 0.132;\\Acc.\ 97.92\% $\to$ 99.44\%} \\
\addlinespace[4pt]
\makecell[l]{\textbf{TinyStories} 0.9M\\(0.90M, 3 seeds, 5M tokens)} & \makecell{TEST PPL ($\downarrow$)\\TEST NLL ($\downarrow$)} & --- & \makecell{19.23 $\pm$ 0.80 (tied)\\2.9561 $\pm$ 0.0410} & \makecell{\textbf{18.73 $\pm$ 0.09}$^\dagger$ (tied)\\\textbf{2.9302 $\pm$ 0.0048}} & \makecell[l]{$-0.50$ PPL vs.\ tied RoPE TF;\\seed SD 0.80 $\to$ 0.09} \\
\addlinespace[4pt]
\makecell[l]{\textbf{WikiText-103} LM\\(3.36M, 15M tokens)} & \makecell{TEST PPL ($\downarrow$)\\Throughput (tok/s)} & --- & \makecell{\textbf{68.57} (NLL 4.2278)\\\textbf{92,702}} & \makecell{80.90 $(S^1)^{96}$ / 81.83 $(S^{15})^{12}$\\2,703 / 16,306} & \makecell[l]{All 5 manifolds converge; trails\\TF in PPL and throughput} \\
\bottomrule
\end{tabular}%
}
\vspace{2pt}
\begin{flushleft}
\footnotesize\textit{Notes:} On \texttt{noisy\_fuzzy\_recall}, unseen queries and equal-vote ties allow converged models to fluctuate by $\approx \pm 0.1\%$ around the finite-sample Bayes Top-1 (67.62\%); all models remain strictly worse than exact Bayes in NLL and KL. $^\dagger$MAD \texttt{fuzzy} and TinyStories 0.9M use the early base spherical M{\"o}bius density implementation ($W=0$, pure hyperbolic Poisson readout with per-position positive weights $w_{p,m}$); the MAD baseline is the official Zoology parameter-matched Transformer (learned positional embeddings, 2 layers, 1 head), whereas all other baselines are tied RoPE Transformers. Full hyperparameters appear in Table~\ref{tab:hparams} and supplementary baselines in Table~\ref{tab:mad_ts}.
\end{flushleft}
\end{table}

\subsection{Non-Saturating Statistical Inference Benchmarks with Exact Bayes Posteriors}

To evaluate probabilistic state tracking without ceiling effects, we construct two non-overlapping sequence benchmarks whose exact Bayes posteriors are computed analytically (full generative equations, exact Bayes recursions, split sizes, and full-vocabulary divergence formulas are detailed in Appendix~\ref{app:benchmarks}).

\paragraph{Time-varying multimodal Bayesian changepoint inference (\texttt{dyn\_bayes\_16}, $V=32$, $C=16$, 4,500 WSD steps).}
The vocabulary consists of 16 keys and 16 values. Each sequence contains 64 key--value pairs in which each active key's latent value distribution undergoes discrete regime changepoints at random times, requiring online multimodal posterior tracking. The exact Bayes reference achieves $\mathrm{NLL}=1.5472$ and $\mathrm{Top\text{-}1}=55.74\%$. We also evaluate zero-shot OOD generalization under a higher changepoint rate and a causal \textbf{Query-Swap} intervention: keeping the first 63 pairs fixed, we replace the final query key with the active key whose contextual posterior differs most strongly, measuring whether predicted probabilities follow the swapped context.

\paragraph{Noisy fuzzy associative recall and conflict detection (\texttt{noisy\_fuzzy\_recall}, $V=145$, $C=48$, 5,000 WSD steps).}
The vocabulary contains 48 keys, 48 values, 48 noise tokens, and 1 delimiter. Test queries partition strictly into four evidence strata: unseen keys (\texttt{ev0}), single observation (\texttt{ev1}), multiple consistent observations (\texttt{cons}), and multiple conflicting observations (\texttt{conflict}). The exact Bayes lower bound is $\mathrm{NLL}=1.3160$, $\mathrm{Top\text{-}1}=67.62\%$, paired with a higher-noise zero-shot OOD test split.

Because later positions in a sequence accumulate more observations on average, correlating state radius directly with target entropy $H^*$ can reflect position confounding. Throughout this paper, every radial correlation is reported as the position-deconfounded residual Spearman correlation $\rho_{\mathrm{pos}}(r, H^*)$ computed after subtracting per-position means.

\subsection{Mechanism Ablations and the Fixed-Radius Double Dissociation}

\begin{figure}[t]
  \centering
  \includegraphics[width=\textwidth]{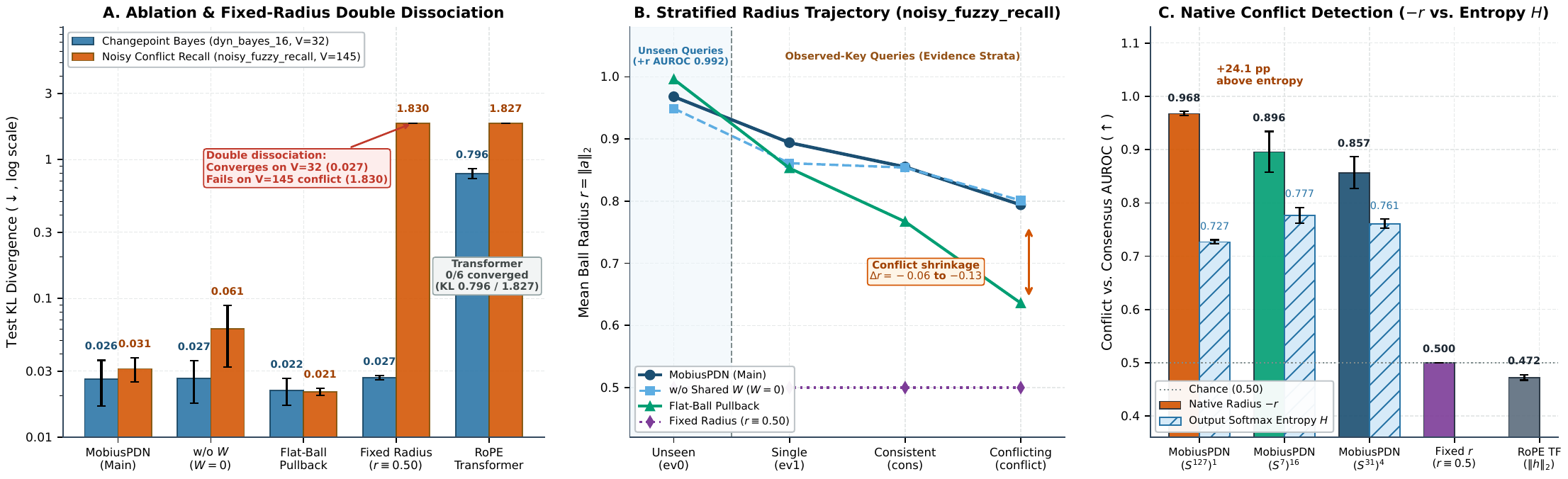}
  \caption{Mechanism analysis on the statistical inference benchmarks. \textbf{(A)} Test KL divergence (log scale) across five models on both tasks, showing the Transformer plateau and the fixed-radius double dissociation. \textbf{(B)} Mean ball radius across the four evidence strata of \texttt{noisy\_fuzzy\_recall}. \textbf{(C)} Conflict vs.\ consensus AUROC using native radius $-r$ compared against output Softmax entropy $H$, fixed radius, and Transformer hidden norm $\|h\|_2$.}
  \label{fig:ablation}
\end{figure}

Table~\ref{tab:ablation} reports 3-seed blind test results on the $(S^{31})^4$ anchor across five model configurations (visualized in Figure~\ref{fig:ablation}A).

\begin{table}[t]
\centering
\caption{Mechanism ablation study on the two exact-Bayes benchmarks at the $(S^{31})^4$ anchor (3-seed mean $\pm$ SD). Parameter offsets are relative to the matched RoPE Transformer.}
\label{tab:ablation}
\resizebox{\textwidth}{!}{%
\begin{tabular}{@{}lccccccc@{}}
\toprule
Configuration ($\Delta$ params vs.\ TF) & \makecell{\texttt{dyn\_bayes\_16}\\conv.\ @ step} & \makecell{\texttt{dyn\_bayes\_16}\\TEST KL ($\downarrow$)} & \makecell{\texttt{dyn\_bayes\_16}\\SwapKL ($\downarrow$)} & \makecell{\texttt{noisy\_fuzzy\_recall}\\conv.\ @ step} & \makecell{\texttt{noisy\_fuzzy\_recall}\\TEST KL ($\downarrow$)} & \makecell{Conflict\\AUROC($-r$) ($\uparrow$)} & \makecell{OOD NLL\\(chg.\ / rec.) ($\downarrow$)} \\
\midrule
\textbf{MobiusPDN (main, $-1{,}552$)} & 3/3@2500 & 0.02632 $\pm$ 0.00955 & 0.0426 & 3/3@3167 & 0.03114 $\pm$ 0.00605 & 0.8565 $\pm$ 0.0299 & 2.1219 / 2.5971 \\
\quad \texttt{w/o shared W} ($W=0$, $-2{,}048$) & 3/3@2833 & 0.02655 $\pm$ 0.00892 & 0.0436 & 3/3@3167 & 0.06065 $\pm$ 0.02844 & 0.7497 $\pm$ 0.1145 & 2.1203 / 2.6196 \\
\quad \texttt{Flat-ball pullback} ($-2{,}048$) & 3/3@2167 & 0.02177 $\pm$ 0.00482 & 0.0367 & 3/3@2000 & 0.02125 $\pm$ 0.00129 & 0.9375 $\pm$ 0.0336 & 2.1197 / 2.5867 \\
\quad \texttt{Fixed radius} ($r \equiv 0.50$, $-2{,}048$) & 3/3@1667$^*$ & 0.02687 $\pm$ 0.00085 & 0.0414 & \textbf{0/3} & 1.83044 $\pm$ 0.00341 & 0.5000 $\pm$ 0.0000 & 2.1300 / 3.6356 \\
\textbf{RoPE Transformer ($+0$)} & \textbf{0/3} & 0.79550 $\pm$ 0.06551 & 1.0272 & \textbf{0/3} & 1.82735 $\pm$ 0.00030 & 0.4723 $\pm$ 0.0050 & 2.5660 / 3.6411 \\
\bottomrule
\end{tabular}%
}
\vspace{2pt}
\begin{flushleft}
\footnotesize\textit{Note:} $^*$On \texttt{dyn\_bayes\_16}, \texttt{Fixed radius} converges only at $\mathrm{lr}=5\times 10^{-4}$ and diverges to the prior plateau at $\mathrm{lr}\in\{10^{-3}, 2\times 10^{-3}\}$ (val KL $0.990$ and $1.226$), whereas full MobiusPDN converges across all three learning rates. Complete TV, NLL, Top-1, ECE, and Brier metrics are given in Table~\ref{tab:ablation_full}.
\end{flushleft}
\end{table}

Table~\ref{tab:ablation} separates four distinct effects. First, under the same learning-rate grid, the RoPE Transformer fails to leave the marginal-frequency plateau on either benchmark (Query-Swap KL $1.0272$), while its residual stream norm $\|h\|_2$ drifts to $25$--$400$ ($400.3$ at $\mathrm{lr}=2\times 10^{-3}$). With $1{,}552$ fewer parameters, MobiusPDN converges on all seeds, lowering test KL to $0.0263$ and $0.0311$ (Top-1 $54.98\%$ and $67.64\%$).

Second, freezing the radius ($r \equiv 0.50$) produces a sharp double dissociation. On low-vocabulary \texttt{dyn\_bayes\_16} ($V=32$), fixed-radius evolution still converges at $\mathrm{lr}=5\times 10^{-4}$ (KL $0.0269$), confirming that bounded spherical geometry and hyperbolic kernel scoring alone prevent norm drift, albeit with a narrow learning-rate window and zero radial uncertainty encoding ($\rho_{\mathrm{pos}}=0$). On high-noise, larger-vocabulary \texttt{noisy\_fuzzy\_recall} ($V=145$), however, fixed-radius fails across every learning rate ($0/3$, KL $1.8304$). Thus the radial concentration degree of freedom $r \in (0,1)$ is necessary once retrieval over larger vocabularies is combined with conflicting evidence.

Third, adding the shared rotation $W \in \mathfrak{so}(32)$ costs only $496$ parameters ($0.06\%$ of the model) yet halves \texttt{noisy\_fuzzy\_recall} test KL from $0.0607$ to $0.0311$, cuts cross-seed SD from $0.0284$ to $0.0061$, and improves conflict AUROC($-r$) from $0.750$ to $0.857$.

Fourth, the flat-ball pullback variant, a fast first-order approximation within our spherical density framework, clarifies a two-way trade-off between exact group closure and finite-step optimization speed. It retains the exact same spherical hyperbolic Poisson density representation, analytic barycenters, and hyperbolic kernel readout, replacing only the M{\"o}bius group update with an additive step $z' = z + \frac{h}{2}\tilde{f}$ in pullback coordinates $z = a/\sqrt{1-\|a\|^2}$, which telescopes across layers into a Euclidean residual sum $z^{(L)} = z^{(0)} + \frac{h}{2}\sum_\ell (\tilde{f}^{\mathrm{attn},(\ell)} + \tilde{f}^{\mathrm{loc},(\ell)})$. Both variants reach virtually identical Top-1 accuracy ($54.98\%$ vs.\ $55.11\%$; $67.64\%$ vs.\ $67.65\%$) and both substantially outperform RoPE Transformer, confirming that the main gain stems from the spherical density representation and hyperbolic readout. Aided by the identity gradient pathway in $z$, the flat-ball variant breaks out earlier under the fixed step budget (step $2{,}167$ vs.\ $2{,}500$ on \texttt{dyn\_bayes\_16}; step $2{,}000$ vs.\ $3{,}167$ on \texttt{noisy\_fuzzy\_recall}), leaving more post-breakout refinement steps and consequently attaining lower finite-budget KL ($0.0218 / 0.0213$), higher 4-sphere conflict AUROC ($0.9375$), and $\approx 1.6\times$ higher throughput. Exact M{\"o}bius evolution, by contrast, introduces zero additive Euclidean residuals, preserves Proposition~\ref{prop:closure} exactly, achieves lower calibration error on \texttt{dyn\_bayes\_16} (ECE $0.0081$ vs.\ $0.0094$), and retains much stronger radial--entropy coupling on changepoint inference ($\rho_{\mathrm{pos}}(r, H^*) = 0.2326 \pm 0.0522$ vs.\ $0.0323 \pm 0.0368$ for flat-ball, Table~\ref{tab:ablation_full}). To isolate pure hyperbolic group evolution without confounding pullback residuals, Sections~\ref{sec:spectrum} and~\ref{sec:lm} use exact M{\"o}bius MobiusPDN as the unified primary model.

\subsection{Radial Behavior Inside the Open Ball and Native Conflict Detection}

By Eq.~\eqref{eq:poisson_kernel}, a smaller radius $r = \|a\|_2$ yields a flatter density over the entire sphere $S^{d-1}$. Yet Figure~\ref{fig:ablation}B shows that on \texttt{noisy\_fuzzy\_recall}, unseen-key queries (\texttt{ev0}), which have the highest target entropy ($H^* = 3.871$), attain the largest average radius ($r = 0.968$), exceeding observed-key queries (\texttt{cons} at $0.855$ and \texttt{conflict} at $0.794$).

This behavior reflects the vocabulary support constraints of both tasks. Of the $145$ tokens in \texttt{noisy\_fuzzy\_recall}, only $48$ are valid answers while $97$ are keys, noise symbols, and the delimiter; for an unseen key, the exact posterior spreads probability uniformly over the $48$ valid values while assigning zero mass to the $97$ non-value tokens. Under the hyperbolic kernel term alone (with $b_v = 0$), sitting at the origin $a = 0$ would yield a uniform distribution over all $145$ tokens, allocating roughly $97/145 \approx 67\%$ of mass to invalid symbols. Although Eq.~\eqref{eq:readout} includes learnable scalar token biases $b_v$ that could in principle suppress non-value tokens at $a = 0$, optimization instead drives unseen-key states to a high-radius region ($r = 0.968$; $0.996$ for flat-ball) where the hyperbolic kernel simultaneously keeps non-value probability mass below $8.5\times 10^{-5}$ and closely matches the uniform distribution over the $48$ valid answers (stratum KL $0.0185$; $0.0037$ for flat-ball). Consequently, the raw radius $+r$ alone separates unseen from observed queries with $\mathrm{AUROC} = 0.992 \pm 0.008$. The same pattern appears at step 1 of \texttt{dyn\_bayes\_16} ($r = 0.987$, stratum KL $0.0028$, where $16$ key tokens must be excluded) and explains why global $\rho_{\mathrm{pos}}(r, H^*) > 0$ ($+0.514$) when all strata are pooled.

Once the query key has appeared in context, radial geometry separates evidence agreement from conflict. Consistent observations (\texttt{cons}) apply aligned driving fields and maintain a high radius ($r = 0.855$; $0.767$ for flat-ball). Conflicting observations (\texttt{conflict}) pull toward distinct value prototypes; partial vector cancellation shifts the state toward an intermediate direction and lowers its radius ($r = 0.794$; $0.636$ for flat-ball). Thus, among observed queries, the negative radius $-r$ detects conflicting contexts directly without any auxiliary probe (Figure~\ref{fig:ablation}C): 4-sphere $(S^{31})^4$ reaches $\mathrm{AUROC} = 0.857 \pm 0.030$ (exceeding its own Softmax entropy at $0.761$), 16-sphere $(S^7)^{16}$ reaches $0.896$, and single-sphere $(S^{127})^1$ reaches $0.968 \pm 0.004$ ($24.1$ percentage points above its own entropy at $0.727$). Both fixed-radius ($0.500$) and RoPE Transformer hidden norms ($0.472$) remain near chance.

\section{Multi-Sphere Product Factorization Spectrum}
\label{sec:spectrum}

\begin{figure}[t]
  \centering
  \includegraphics[width=\textwidth]{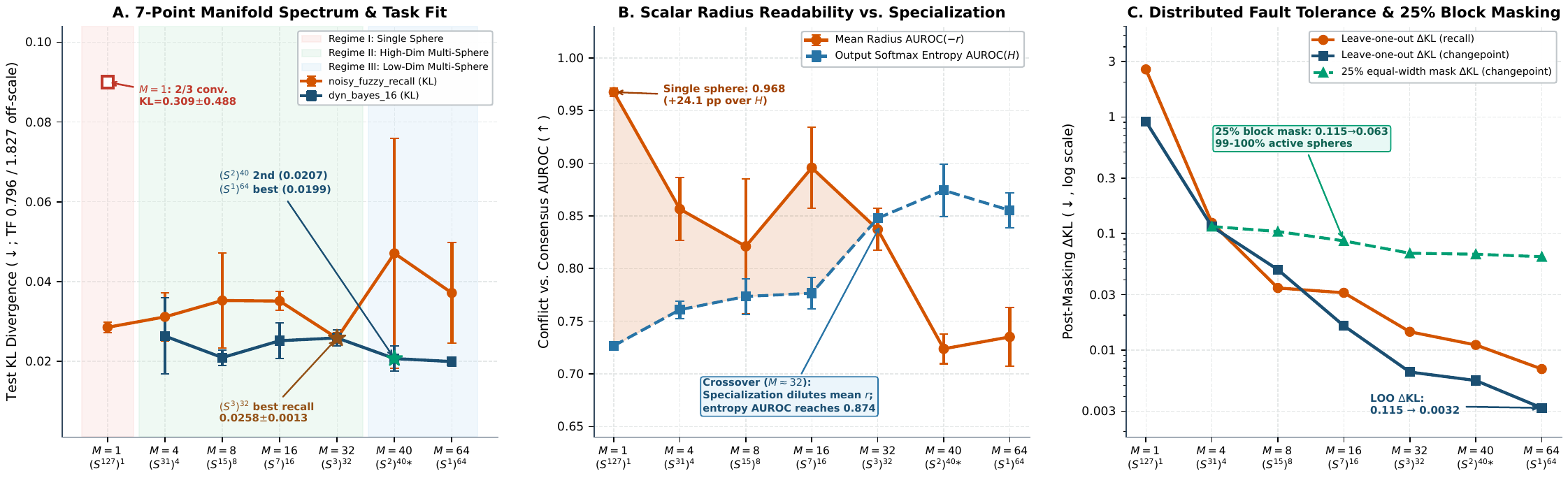}
  \caption{7-point multi-sphere factorization spectrum of MobiusPDN. \textbf{(A)} Test KL divergence across both benchmarks showing three geometric regimes. \textbf{(B)} Trade-off between mean-radius conflict AUROC($-r$) and output Softmax entropy AUROC($H$), crossing near $M \approx 32$. \textbf{(C)} Post-masking $\Delta\mathrm{KL}$ (log scale) for leave-one-out sphere masking and 25\% equal-width block masking.}
  \label{fig:spectrum}
\end{figure}

Holding the architecture fixed to unified MobiusPDN and enforcing $N_{\mathrm{MobiusPDN}} \le N_{\mathrm{TF}}$, we sweep seven product factorizations spanning two orders of magnitude in population count: six power-of-two manifolds with exact total width $D = M \cdot d = 128$ ($(S^{127})^1$, $(S^{31})^4$, $(S^{15})^8$, $(S^7)^{16}$, $(S^3)^{32}$, $(S^1)^{64}$), plus the physical two-sphere $(S^2)^{40}$ ($d=3$, $M=40$, $D=120$, 4 heads of dimension 30) connecting directly to three-dimensional spherical oscillator studies~\cite{ding2026bifurcation}. All six multi-sphere configurations ($M \ge 4$) converge on $3/3$ seeds on both benchmarks, whereas the single sphere $(S^{127})^1$ fails on one seed of \texttt{dyn\_bayes\_16} ($2/3$). Table~\ref{tab:spectrum} and Figure~\ref{fig:spectrum} summarize the spectrum (supplementary metrics appear in Table~\ref{tab:spectrum_full}).

\begin{table}[t]
\centering
\caption{7-point multi-sphere product factorization spectrum of unified MobiusPDN under a fixed parameter cap ($N_{\mathrm{MobiusPDN}} \le N_{\mathrm{TF}}$; 3-seed test mean $\pm$ SD).}
\label{tab:spectrum}
\resizebox{\textwidth}{!}{%
\begin{tabular}{@{}lccccccc@{}}
\toprule
Manifold $(S^{d-1})^M$ & \makecell{Recall\\TEST KL ($\downarrow$)} & \makecell{Conflict\\AUROC($-r / H$)} & \makecell{Changepoint\\conv.\ / TEST KL ($\downarrow$)} & \makecell{Changepoint\\$\rho_{\mathrm{pos}}(r,H^*)$} & \makecell{Mean radius $r_{\mathrm{mean}}$\\(rec.\ / chg.)} & \makecell{Cross-sphere $\sigma_r$\\(rec.\ / chg.)} & \makecell{LOO $\Delta$KL\\(rec.\ / chg.)} \\
\midrule
$(S^{127})^1$ ($M=1$) & 0.02852 $\pm$ 0.00133 & \textbf{0.9675} / 0.7267 & 2/3 / 0.30882 $\pm$ 0.48758 & $-0.043$ & 0.851 / 0.841 & 0.000 / 0.000 & 2.562 / 0.916 \\
$(S^{31})^4$ ($M=4$, anchor) & 0.03114 $\pm$ 0.00605 & 0.8565 / 0.7609 & 3/3 / 0.02632 $\pm$ 0.00955 & $+0.233$ & 0.867 / 0.809 & 0.044 / 0.054 & 0.124 / 0.115 \\
$(S^{15})^8$ ($M=8$) & 0.03524 $\pm$ 0.01192 & 0.8211 / 0.7735 & 3/3 / 0.02093 $\pm$ 0.00194 & $+0.314$ & 0.820 / 0.714 & 0.083 / 0.086 & 0.034 / 0.049 \\
$(S^7)^{16}$ ($M=16$) & 0.03511 $\pm$ 0.00238 & 0.8957 / 0.7766 & 3/3 / 0.02516 $\pm$ 0.00444 & $+0.324$ & 0.784 / 0.636 & 0.083 / 0.141 & 0.031 / 0.016 \\
\textbf{$(S^3)^{32}$} ($M=32$) & \textbf{0.02580 $\pm$ 0.00131} & 0.8371 / 0.8478 & 3/3 / 0.02586 $\pm$ 0.00201 & $+0.372$ & 0.650 / 0.562 & 0.131 / 0.169 & 0.014 / 0.007 \\
\textbf{$(S^2)^{40}$} ($M=40$, 2-sphere) & 0.04707 $\pm$ 0.02886 & 0.7238 / \textbf{0.8743} & 3/3 / \textbf{0.02069 $\pm$ 0.00318} & $\mathbf{+0.458}$ & 0.585 / 0.506 & 0.142 / 0.182 & 0.011 / 0.006 \\
\textbf{$(S^1)^{64}$} ($M=64$) & 0.03714 $\pm$ 0.01261 & 0.7351 / 0.8553 & 3/3 / \textbf{0.01993 $\pm$ 0.00120} & $+0.396$ & 0.569 / 0.450 & \textbf{0.179 / 0.195} & \textbf{0.007 / 0.003} \\
\bottomrule
\end{tabular}%
}
\vspace{2pt}
\begin{flushleft}
\footnotesize\textit{Note:} Parameter counts are $810.1\mathrm{k}$--$811.8\mathrm{k}$ vs.\ $812.0\mathrm{k}$ (TF) on \texttt{noisy\_fuzzy\_recall}, and $795.7\mathrm{k}$--$797.2\mathrm{k}$ vs.\ $797.5\mathrm{k}$ (TF) on \texttt{dyn\_bayes\_16}.
\end{flushleft}
\end{table}

\subsection{Three Geometric Regimes and Task--Geometry Fit}

Increasing $M$ from $1$ to $64$ while reducing per-sphere dimension from $S^{127}$ to $S^1$ divides performance into three regimes (Figure~\ref{fig:spectrum}A):
\begin{itemize}
  \item \textbf{Regime I: Single high-dimensional sphere ($(S^{127})^1$).} Because all conflicting evidence must cancel inside a single ball, scalar radius conflict detection reaches the spectrum maximum of $0.9675 \pm 0.0040$. However, a single sphere is too rigid for tracking multiple simultaneous changepoint regimes on \texttt{dyn\_bayes\_16}, failing on $1/3$ seeds (KL $0.3088 \pm 0.4876$, SwapKL $0.4091$) and providing zero single-point fault tolerance (leave-one-out $\Delta\mathrm{KL} = 0.916$ and $2.562$).
  \item \textbf{Regime II: High-dimensional multi-sphere ($M \in \{4, 8, 16, 32\}$).} All $24$ runs across both tasks converge ($100\%$), balancing large-vocabulary packing, training speed ($83.9\mathrm{k}$--$95.5\mathrm{k}$ tok/s), and direct radial readability. On $V=145$ \texttt{noisy\_fuzzy\_recall}, $(S^3)^{32}$ attains the lowest test KL across the entire spectrum ($0.02580 \pm 0.00131$, TV $0.0511$) at $83.9\mathrm{k}$ tok/s, outperforming both $(S^{31})^4$ ($0.03114$) and $(S^1)^{64}$ ($0.03714$). Meanwhile $(S^{15})^8$ offers the best throughput--accuracy balance ($93.0\mathrm{k}$/$95.5\mathrm{k}$ tok/s; \texttt{dyn\_bayes\_16} KL $0.02093$).
  \item \textbf{Regime III: Low-dimensional multi-sphere ($(S^2)^{40}$ and $(S^1)^{64}$).} Multimodal changepoint tracking peaks here: $(S^1)^{64}$ and $(S^2)^{40}$ rank first and second on \texttt{dyn\_bayes\_16} (KL $0.01993$ and $0.02069$; breakout in $1{,}333$ and $1{,}500$ steps; SwapKL $0.0322$ and $0.0327$). The two-sphere $(S^2)^{40}$ also yields the highest position-deconfounded correlation ($\rho_{\mathrm{pos}} = +0.458$) and lowest calibration errors on noisy recall (ECE $0.0205$, OOD ECE $0.0891$). On $V=145$ recall, however, low per-sphere dimension ($d \in \{2,3\}$) crowds prototypes, and rising cross-sphere radius spread ($\sigma_r = 0.142$--$0.195$) dilutes a plain arithmetic mean of radii, causing AUROC($-r$) to drop to $0.724$--$0.735$ beyond $M \approx 32$ where output entropy AUROC($H$) ($0.855$--$0.874$) overtakes it (Figure~\ref{fig:spectrum}B).
\end{itemize}

\subsection{Population Utilization and Distributed Fault Tolerance}

Masking audits (Table~\ref{tab:spectrum} and Table~\ref{tab:spectrum_full}) show that multi-sphere factorization avoids channel collapse. Across $M=4$ to $M=64$, effective population utilization $N_{\mathrm{eff}}/M$ remains $99\%$--$100\%$ with near-zero pairwise directional cosine between populations ($-0.023$ to $+0.007$). Leave-one-out sphere masking $\Delta\mathrm{KL}$ drops smoothly with $M$, from $0.1151$ to $0.0032$ on \texttt{dyn\_bayes\_16} and from $0.1238$ to $0.0069$ on \texttt{noisy\_fuzzy\_recall}. More stringently, masking a fixed $25\%$ of total width ($M/4$ spheres simultaneously) still lowers \texttt{dyn\_bayes\_16} $\Delta\mathrm{KL}$ monotonically from $0.1151$ to $0.0634$ (Figure~\ref{fig:spectrum}C), demonstrating genuinely distributed, fault-tolerant coding.

\section{Language Modeling, Public Recall Benchmarks, and Geometric Scaling Laws}
\label{sec:lm}

\subsection{WikiText-103 (3.36M) Natural Language Modeling}

To evaluate unified MobiusPDN on open-vocabulary natural language, we test five manifolds (including $(S^2)^{64}$) on WikiText-103 ($V=8{,}192$ ByteLevel BPE, sequence length $P=256$, total width $D=192$, 4 layers, 6 heads, 15M training tokens, $\mathrm{lr}=0.004$, seed 2026) against a parameter-matched tied RoPE Transformer trained on the exact same cached token stream. Results are reported in Table~\ref{tab:wt103} and Figure~\ref{fig:lm}A--B.

\begin{table}[t]
\centering
\caption{WikiText-103 language modeling results (3.36M parameters, 15M tokens, $\mathrm{lr}=0.004$, identical token stream and cache across all rows).}
\label{tab:wt103}
\resizebox{\textwidth}{!}{%
\begin{tabular}{@{}lccccccc@{}}
\toprule
Model \& manifold & Params ($\Delta$ vs.\ TF) & VAL PPL ($\downarrow$) & TEST NLL ($\downarrow$) & TEST PPL ($\downarrow$) & $r_{\mathrm{mean}}$ & $\sigma_r$ & Throughput (tok/s) \\
\midrule
MobiusPDN $(S^{31})^6$ & 3,359,960 ($-936$) & 83.80 & 4.4083 & 82.13 & 0.805 & 0.110 & 24,557 \\
MobiusPDN $(S^{15})^{12}$ & 3,360,652 ($-244$) & 83.25 & 4.4046 & 81.83 & 0.746 & 0.135 & 16,306 \\
MobiusPDN $(S^3)^{48}$ & 3,360,562 ($-334$) & 83.07 & 4.4051 & 81.86 & 0.594 & 0.176 & 5,201 \\
MobiusPDN $(S^2)^{64}$ & 3,360,039 ($-857$) & 83.33 & 4.4102 & 82.28 & 0.565 & 0.190 & 3,957 \\
\textbf{MobiusPDN $(S^1)^{96}$} & 3,360,505 ($-391$) & \textbf{82.67} & \textbf{4.3932} & \textbf{80.90} & 0.530 & 0.217 & 2,703 \\
\midrule
\textbf{RoPE Transformer (matched)} & 3,360,896 ($+0$) & \textbf{70.91} & \textbf{4.2278} & \textbf{68.57} & --- & --- & \textbf{92,702} \\
\bottomrule
\end{tabular}%
}
\end{table}

Table~\ref{tab:wt103} and Figure~\ref{fig:lm}A--B clarify both the strengths and current ceiling of pure spherical density modeling on open-vocabulary text. In early diagnostic training curves (Figure~\ref{fig:lm}B), a spherical flat-ball variant with per-position positive kernel weights leads the best-LR RoPE Transformer across all six low-data checkpoints from 1M to 6M tokens (validation NLL $5.7723$ vs.\ $5.9436$ at 1M tokens, roughly $60$ PPL lower), reflecting strong regularization from bounded geometry when data are sparse. Beyond 6M tokens, however, shared prototype radii approach $0.93$--$0.95$ and the Transformer overtakes.

At the full 15M-token endpoint, all five unified MobiusPDN configurations converge reliably (test PPL $80.90$--$82.28$, best at $(S^1)^{96}$ with $80.90$), yet trail the matched RoPE Transformer ($68.57$) by $0.165$--$0.182$ nats. In addition, evaluating the element-wise logarithm in Eq.~\eqref{eq:readout} over $V=8{,}192$ prototypes incurs memory-bandwidth cost proportional to $M$, lowering throughput to $2{,}703$ tok/s at $M=96$. Balancing perplexity and speed, $(S^{15})^{12}$ ($81.83$ PPL at $16.3\mathrm{k}$ tok/s) and $(S^{31})^6$ ($82.13$ PPL at $24.6\mathrm{k}$ tok/s) offer the most practical large-vocabulary operating points.

\subsection{MAD Associative Recall and TinyStories (0.9M) Blind Tests}

\begin{figure}[t]
  \centering
  \includegraphics[width=\textwidth]{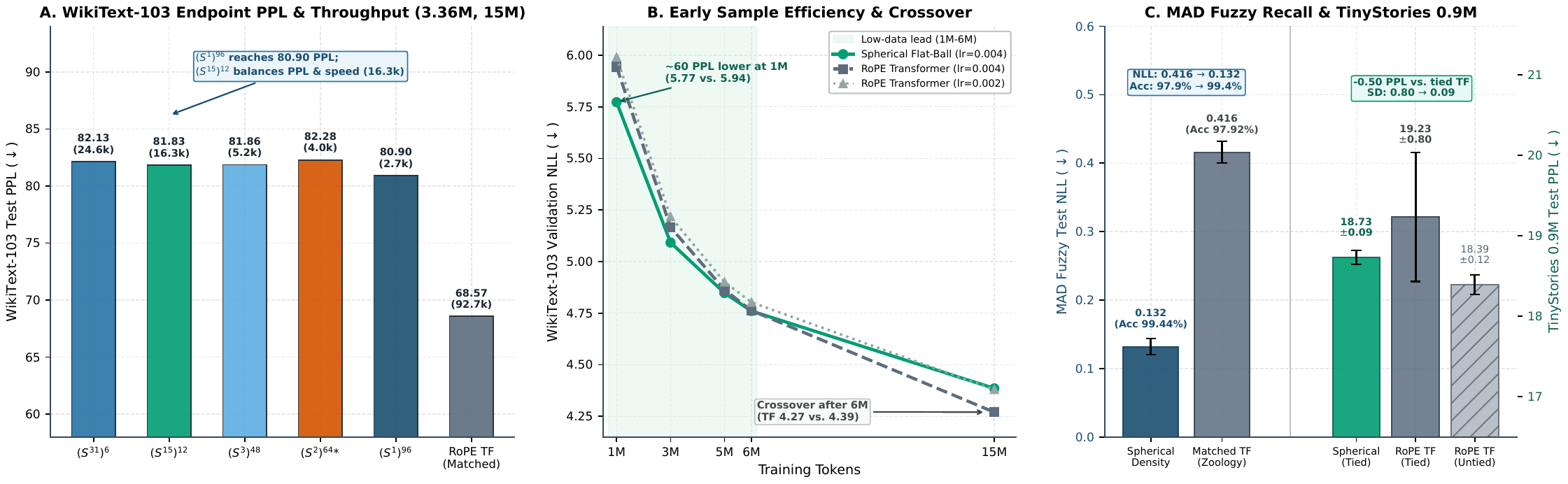}
  \caption{Language modeling and public recall benchmarks. \textbf{(A)} WikiText-103 (3.36M, 15M tokens) endpoint test PPL and throughput across five MobiusPDN manifolds versus the matched RoPE Transformer. \textbf{(B)} Early 1M--6M token sample-efficiency lead and post-6M crossover in diagnostic WikiText-103 curves. \textbf{(C)} Three-seed blind test comparison on MAD \texttt{fuzzy} recall and TinyStories 0.9M.}
  \label{fig:lm}
\end{figure}

On two additional public benchmarks (summarized in Table~\ref{tab:overview} and Figure~\ref{fig:lm}C, with full details in Table~\ref{tab:mad_ts}), we evaluated the early base spherical M{\"o}bius density model ($W=0$, pure hyperbolic Poisson readout with per-position positive weights $w_{p,m}$) over three seeds. On MAD \texttt{fuzzy-in-context-recall} ($5{,}000$ held-out test problems, $251\mathrm{k}$ parameters), we match total parameter count using a 3-layer 4-head $D=80$ spherical density model against the official Zoology 2-layer 1-head $D=128$ Transformer baseline (an equal-depth, equal-head control is left for future revision). On this held-out split, the spherical M{\"o}bius density reduces test NLL from $0.41610 \pm 0.01544$ to $0.13177 \pm 0.01188$ and raises solvable recall accuracy from $97.92 \pm 0.39\%$ to $99.44 \pm 0.19\%$. On TinyStories 0.9M (5M training tokens, $54.5\mathrm{k}$ held-out test tokens, $D=112$, 3 layers, 4 heads), the tied spherical density model achieves test PPL $18.73 \pm 0.09$, outperforming the parameter-matched tied RoPE Transformer ($19.23 \pm 0.80$, lowering PPL by $0.50$ and seed SD from $0.80$ to $0.09$; within $0.0182$ NLL of an untied reference Transformer at $18.39 \pm 0.12$).

\subsection{Cross-Domain Geometric Scaling Laws}

\begin{figure}[t]
  \centering
  \includegraphics[width=0.92\textwidth]{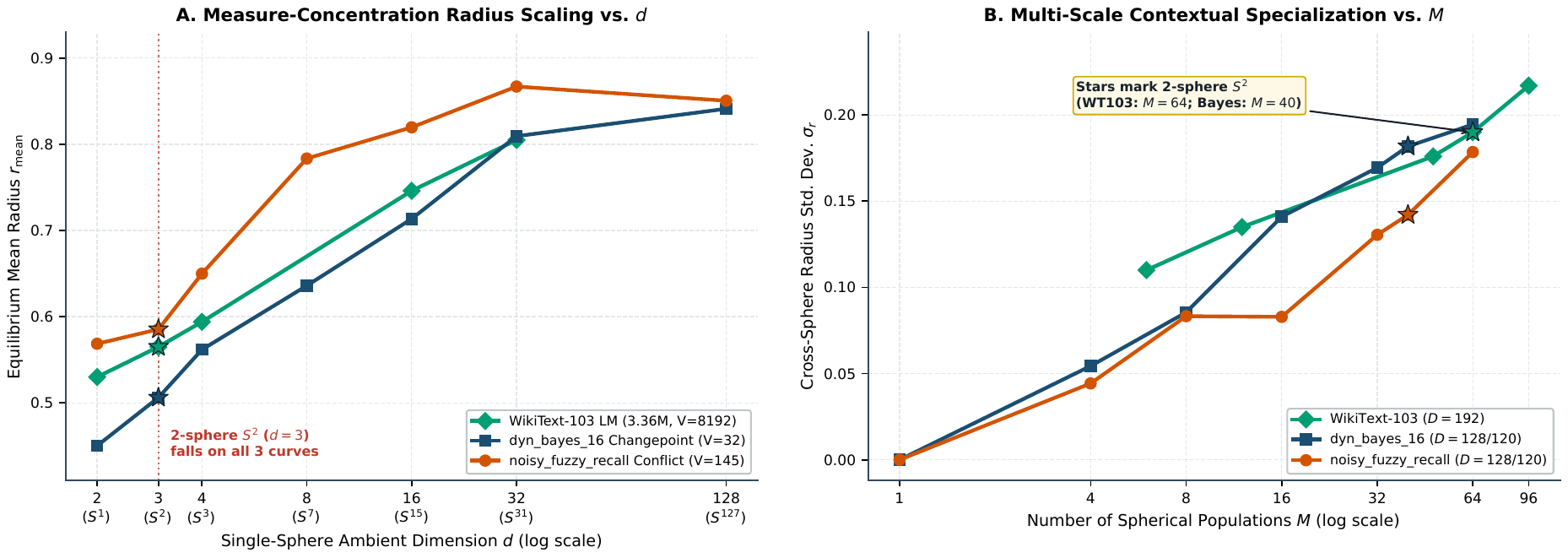}
  \caption{Cross-domain geometric scaling laws across WikiText-103, \texttt{dyn\_bayes\_16}, and \texttt{noisy\_fuzzy\_recall}. \textbf{(A)} Equilibrium mean radius $r_{\mathrm{mean}}$ expands monotonically with single-sphere ambient dimension $d$. \textbf{(B)} Same-position cross-sphere radius standard deviation $\sigma_r$ increases monotonically with population count $M$. Stars denote the two-sphere $S^2$ ($d=3$).}
  \label{fig:scaling}
\end{figure}

Comparing WikiText-103 (Table~\ref{tab:wt103}), \texttt{dyn\_bayes\_16}, and \texttt{noisy\_fuzzy\_recall} (Table~\ref{tab:spectrum}), Figure~\ref{fig:scaling} reveals two monotonic geometric scaling laws shared across statistical inference and natural language:
\begin{enumerate}
  \item \textbf{Measure-concentration radius scaling (Figure~\ref{fig:scaling}A).} Equilibrium mean radius $r_{\mathrm{mean}}$ contracts monotonically as single-sphere ambient dimension $d$ decreases across all three domains: from $0.805$ to $0.530$ on WikiText-103, from $0.841$ to $0.450$ on \texttt{dyn\_bayes\_16}, and from $0.867$ to $0.569$ on \texttt{noisy\_fuzzy\_recall}. This mirrors geometric measure concentration on high-dimensional spheres, where larger $r$ is needed to maintain equivalent hyperbolic Poisson sharpness as surface area concentrates near the equator.
  \item \textbf{Multi-scale contextual specialization (Figure~\ref{fig:scaling}B).} The cross-sphere radius standard deviation $\sigma_r$ at a given token position grows monotonically with population count $M$ across all three tasks ($0.110 \to 0.217$ on WikiText-103; $0.000 \to 0.195$ on \texttt{dyn\_bayes\_16}; $0.000 \to 0.179$ on \texttt{noisy\_fuzzy\_recall}). In addition, the two-sphere $S^2$ ($d=3$, starred in Figure~\ref{fig:scaling}) falls cleanly between $S^3$ and $S^1$ on all six curves, verifying the geometric consistency of our arbitrary-dimension formulation.
\end{enumerate}

\section{Related Work, Limitations, and Future Directions}

\subsection{Related Work and Architectural Positioning}

Our formulation draws directly from low-dimensional reductions of coupled oscillators and hyperbolic harmonic analysis: Ott--Antonsen reduction~\cite{ott2008low}, M{\"o}bius group action on the circle~\cite{marvel2009identical}, spherical hyperbolic Poisson reduction~\cite{lipton2021kuramoto}, harmonic analysis on the hyperbolic ball~\cite{stoll2016harmonic}, and phase-lag bifurcation analysis on $S^2$~\cite{ding2026bifurcation}. Two active lines of machine learning research intersect with this foundation.

In oscillatory attention and synchronization networks, AKOrN~\cite{miyato2025akorn} replaces standard neurons with coupled spherical oscillators for feature binding, while Kuramoto Attention~\cite{nunley2026kuramoto} and Frustrated Synchronization Networks (FSN)~\cite{nunley2026frustrated} cast self-attention as toroidal or frustrated synchronization. Attention by Synchronization~\cite{pasqualetti2026attention} and Selective Synchronization Attention (SSA)~\cite{hays2026ssa} derive attention weights from oscillator synchronization steady states, yielding sparse phase-locked selection in SSA. Relatedly, KoPE~\cite{xiao2026kope} injects Kuramoto phase encoding into vision Transformers, and Li et al.~\cite{li2026diverse} analyze deep linear Transformers as particle systems via Watanabe--Strogatz reduction. These designs either restrict states to fixed-norm unit spheres or tori (lacking an evolvable radial concentration $r \in (0,1)$) or apply oscillator phases to modulate a Euclidean residual backbone.

In hyperbolic distributions and Busemann-energy modeling, Ghadimi Atigh et al.~\cite{ghadimi2021busemann} introduced hyperbolic Busemann learning with ideal prototypes. Ja{\'c}imovi{\'c} and collaborators developed manifold oscillator swarms, conformally natural distributions on the Poincar{\'e} disc, and group-theoretic hyperbolic learning~\cite{jacimovic2024kuramoto,jacimovic2024conformally,jacimovic2024barycenters,jacimovic2025group}, culminating in EmBolic~\cite{kapic2026embolic} for text emotion classification. More recently, BusemannFormer~\cite{yao2026busemannformer} defines horospherical self-attention for hyperbolic graphs, and LBLM~\cite{anonymous2026lblm} combines a Euclidean Transformer backbone with Lorentz Busemann output scoring.

Table~\ref{tab:related} compares MobiusPDN against these architectures along four structural axes: MobiusPDN applies closed multi-population hyperbolic Poisson density dynamics end-to-end across input, evolution, and readout, distinguishing it both from fixed-norm unit-sphere synchronization models and from Euclidean-backbone hyperbolic-head hybrids.

\begin{table}[t]
\centering
\caption{Structural comparison of MobiusPDN with recent oscillatory-attention and hyperbolic sequence models.}
\label{tab:related}
\resizebox{\textwidth}{!}{%
\begin{tabular}{@{}lllll@{}}
\toprule
Method & Hidden state space & Evolvable radius $r \in (0,1)$ & State evolution & Output / vocabulary readout \\
\midrule
AKOrN~\cite{miyato2025akorn} & Unit spheres $(S^{d-1})^M$ & No (unit norm) & Discrete spherical Kuramoto & Euclidean linear head \\
Kuramoto Attn / FSN~\cite{nunley2026kuramoto,nunley2026frustrated} & Torus $(S^1)^M$ phases & No (phase only) & Toroidal / frustrated sync.\ flow & Phase / Euclidean linear readout \\
SSA~\cite{hays2026ssa} / KoPE~\cite{xiao2026kope} & Euclidean + phase modulation & No & Residual + sync.\ / phase encoding & Euclidean linear head \\
EmBolic~\cite{kapic2026embolic} & Poincar{\'e} disc $\mathbb{B}^2$ densities & Yes ($d=2$ disc) & Conformal barycenter + Busemann & Text classification (non-AR) \\
BusemannFormer~\cite{yao2026busemannformer} / LBLM~\cite{anonymous2026lblm} & Lorentz or Euclidean backbone & Embed.\ or head only & Horospherical attn.\ / Euclidean TF & Lorentz Busemann scoring \\
\textbf{MobiusPDN (ours)} & \textbf{Product open balls $(\mathbb{B}^d)^M$ ($d \ge 2$)} & \textbf{Yes ($\kappa = -\log(1-r^2)$)} & \textbf{Exact M{\"o}bius group + shared $W \in \mathfrak{so}(d)$} & \textbf{Static-weight hyperbolic Poisson log-kernel} \\
\bottomrule
\end{tabular}%
}
\end{table}

\subsection{Limitations and Future Directions}

Our empirical findings point to three concrete limitations. First, at the 15M-token endpoint on WikiText-103 (3.36M), MobiusPDN ($80.90$--$82.28$ PPL) remains $0.165$--$0.182$ nats behind the matched RoPE Transformer ($68.57$ PPL). Training diagnostics indicate that shared prototype radii approach $0.93$--$0.95$ past 6M tokens, attenuating radial gradients; additionally, representing each token by a single unimodal prototype limits polysemy modeling for high-frequency words. Multi-modal mixtures per token and adaptive curvature schedules are natural next steps.

Second, the large-vocabulary readout in Eq.~\eqref{eq:readout} evaluates element-wise logarithms over $(P, M, V)$ distance tables, causing memory-bandwidth overhead to grow linearly with $M$ ($24.6\mathrm{k}$ tok/s at $M=6$ vs.\ $2.7\mathrm{k}$ tok/s at $M=96$ for $V=8{,}192$). Fused Triton/CUDA kernels that perform tiled inner products, log-kernel scoring, and cross-population reduction in on-chip SRAM, together with hierarchical spherical indexing or multi-sphere extensions of the faster flat-ball update, are needed to close the throughput gap.

Third, our WikiText-103 runs are currently limited to single-seed 3.36M models, and cross-position attention weights still use RoPE dot products between analytic barycenters. Scaling to $30\mathrm{M}$--$100\mathrm{M}$ parameters with multiple seeds and replacing barycenter dot products with hyperbolic Poincar{\'e} distances or Bhattacharyya density overlaps remain important open directions.

\section{Conclusion}

We presented MobiusPDN, an autoregressive sequence model that operates end-to-end in a multi-sphere probability-density space. Combining an exact open-ball-preserving M{\"o}bius group update, a globally shared antisymmetric rotation $W \in \mathfrak{so}(d)$, analytic density barycenters, and direct hyperbolic Poisson log-kernel readout, MobiusPDN trains stably without Euclidean vector residuals or linear classification heads. Across five parameter-matched benchmarks, MobiusPDN trails a tuned RoPE Transformer in endpoint perplexity and large-vocabulary throughput on WikiText-103, yet exhibits clear advantages in multimodal Bayesian posterior tracking, noisy conflict integration, probe-free radial uncertainty detection, and distributed multi-sphere fault tolerance, while obeying two consistent cross-domain geometric scaling laws. Ablations further clarify that exact M{\"o}bius evolution provides strict residual-free PDE closure, whereas its first-order pullback counterpart serves as a practical $\approx 1.6\times$ faster approximation within the same spherical density representation.

\section*{Disclosure of AI Assistance}

Large language model-based coding and writing assistants were used under the authors' supervision to assist with software implementation (training, evaluation, and plotting scripts), English language editing, and \LaTeX{} formatting. The research conception, mathematical formulation, experimental design, execution, and scientific analysis were directed by the authors. All mathematical derivations, numerical operators, experimental results, and bibliographic references were verified by the authors, who take full responsibility for the entire content of this manuscript.

\bibliographystyle{unsrtnat}
\bibliography{refs}

\clearpage
\appendix

\renewcommand{\theequation}{A.\arabic{equation}}
\renewcommand{\theHequation}{A.\arabic{equation}}
\setcounter{equation}{0}
\renewcommand{\thetable}{A\arabic{table}}
\renewcommand{\theHtable}{A\arabic{table}}
\setcounter{table}{0}

\section{Numerically Stable Implementation and Operator Verification}
\label{app:numerical}

\subsection{Cancellation-Free Log-Margin Group Update and Implementation Details}
\label{app:impl}

As a ball state approaches the boundary ($\|a\|_2 \to 1^-$), computing $1 - \|a\|_2^2$ directly suffers from catastrophic cancellation in floating-point arithmetic. MobiusPDN therefore tracks $(a, \kappa)$ jointly, where $\kappa = -\log(1 - \|a\|_2^2) \ge 0$ and $q = e^{-\kappa} = 1 - \|a\|_2^2$. For a constant effective driving field $\tilde{f} = \beta_m f$ over step size $h$, set $s = h\|\tilde{f}\|_2$, $\hat{f} = \tilde{f}/\|\tilde{f}\|_2$, decompose $a$ into parallel and orthogonal parts $a_\parallel = \langle a, \hat{f}\rangle$ and $a_\perp = a - a_\parallel \hat{f}$, and define the strictly positive cancellation-free auxiliary quantities
\begin{equation}
  \omega_+ = \begin{cases} 1 + a_\parallel, & a_\parallel \ge 0, \\ \dfrac{q + \|a_\perp\|^2}{1 - a_\parallel}, & a_\parallel < 0, \end{cases}
  \qquad
  \omega_- = \begin{cases} 1 - a_\parallel, & a_\parallel \le 0, \\ \dfrac{q + \|a_\perp\|^2}{1 + a_\parallel}, & a_\parallel > 0, \end{cases}
  \qquad
  N_\pm^2 = \|a_\perp\|^2 + \omega_\pm^2.
  \label{eq:app_omega}
\end{equation}
Multiplying numerator and denominator of the exact hyperboloid Lorentz pushforward by $e^{-s}$ eliminates exponential overflow and yields the exact cancellation-free update:
\begin{equation}
  D_s = \tfrac{1}{2} N_+^2 + \tfrac{1}{2} e^{-2s} N_-^2 + e^{-s} q, \quad
  a' = \frac{2 e^{-s} a_\perp + \tfrac{1}{2}(N_+^2 - e^{-2s} N_-^2)\hat{f}}{D_s}, \quad
  \kappa' = \kappa + s + \log\!\left(\tfrac{1}{2} D_s\right).
  \label{eq:app_update}
\end{equation}
For $s^2 < 10^{-4}$, a fourth-order singularity-free Taylor expansion matches Eq.~\eqref{eq:app_update} smoothly. For the odd dimension $d=3$ ($S^2$), Eq.~\eqref{eq:mu_hypergeom} reduces to $\mu_2(r) = \frac{1+r^2}{2r^2} - \frac{(1-r^2)^2}{2r^3}\artanh r$, evaluated near the origin via its power series and near the boundary via $2\artanh r = 2\log(1+r) + \kappa$ to remove both endpoint singularities. In the single-population case $M=1$, cross-population normalization $\Norm_1(\kappa)$ in Eq.~\eqref{eq:field_input} is replaced by an order-preserving log scaling $w \cdot \log(1 + \kappa) + b$ with identical parameter count. For large vocabularies, Eq.~\eqref{eq:readout} uses $q_a q_z + \|a - \zeta\|^2 \equiv q_a q_z + \max(0, \|a\|^2 + \|\zeta\|^2 - 2\langle a, \zeta\rangle)$ with vocabulary-chunked matrix multiplications to avoid materializing 4D distance tensors.

\subsection{Offline High-Precision Operator Verification}

Table~\ref{tab:op_verify} summarizes offline accuracy checks for all core geometric operators across every sphere dimension studied in this paper.

\begin{table}[htbp]
\centering
\caption{Offline high-precision numerical verification of core MobiusPDN geometric operators.}
\label{tab:op_verify}
\resizebox{\textwidth}{!}{%
\begin{tabular}{@{}llll@{}}
\toprule
Geometric operator & Dimensions \& range tested & Reference benchmark & Observed max error \\
\midrule
Analytic barycenter $\mu_{d-1}(r)$ (Eq.~\ref{eq:mu_hypergeom}) & $d \in \{2,3,4,8,16,32,128\}$ & 256-pt Gauss--Legendre quadrature & FP64 $4.45\times 10^{-13}$; FP32 $8.06\times 10^{-7}$ \\
Log-margin M{\"o}bius update (Eq.~\ref{eq:app_update}) & $d \in \{2,3,4,8,16,32,128\}$ & Scaling-and-squaring $\exp(hH)$ & $\|a-a_{\mathrm{ref}}\|_\infty = 2.33\times 10^{-15}$; $S^2$: $4.44\times 10^{-16}$ \\
Shared Cayley rotation $SO(d)$ & $d \in \{2,3,4,8,16,32,128\}$ & $R^\top R = I_d$ and $\det R = 1$ & Orthog.\ err.\ $1.11\times 10^{-15}$; $SO(3)$: $2.22\times 10^{-16}$ \\
Chunked vs.\ explicit readout log-denom. & $d \in \{2,3,4,32\}$, up to $\kappa=40$ & Explicit $\|a-\zeta\|^2$ & Forward $7.99\times 10^{-15}$; backward grad.\ $<10^{-8}$ \\
\bottomrule
\end{tabular}%
}
\end{table}

\subsection{Hyperparameter and Optimizer Ledger}

Table~\ref{tab:hparams} lists the complete model dimensions, dynamical hyperparameters, and AdamW parameter-group settings across all five benchmarks.

\begin{table}[t]
\centering
\caption{Architecture specifications, dynamical hyperparameters, and optimizer settings across all five benchmarks (strictly FP32).}
\label{tab:hparams}
\resizebox{\textwidth}{!}{%
\begin{tabular}{@{}lccccl@{}}
\toprule
Benchmark & $(V, P)$ & $(D, L, \text{heads})$ & $(h, \lambda_{\mathrm{prior}}, \alpha_0, \varepsilon)$ & Prototype LR mult.\ \& weight decay & Budget \& schedule \\
\midrule
\texttt{dyn\_bayes\_16} (main) & $(32, 128)$ & $(128^\star, 4, 4)$ & $(0.40, 0.005, 0.35, 0.02)$ & Proto $2\sqrt{32/d}\times$ (wd$=0$); mat.\ wd$=0.01$; TF emb.\ wd$=0.01$ & 4,500 WSD, bs$=64$, LR $\{5\text{e-}4,1\text{e-}3,2\text{e-}3\}$ \\
\texttt{noisy\_fuzzy\_recall} (main) & $(145, 128)$ & $(128^\star, 4, 4)$ & $(0.40, 0.005, 0.35, 0.02)$ & Same as above & 5,000 WSD, bs$=64$, LR $\{5\text{e-}4,1\text{e-}3,2\text{e-}3\}$ \\
WikiText-103 (main) & $(8192, 256)$ & $(192, 4, 6)$ & $(0.60, 0.002, 0.25, 0.05)$ & Proto $\frac{0.85/\sqrt{d}}{0.04}\times$ (both emb.\ wd$=10^{-4}$); mat.\ wd$=0.01$ & 15M tokens cosine, bs$=32$, LR$=4\text{e-}3$ \\
MAD \texttt{fuzzy} (base) & MAD, $P=128$ & $(80,3,4)$ vs.\ $(128,2,1)$ & $(0.50, 0.03, -, 0.05)$, $W=0$, $w_{p,m}$ & Shared prototypes, LR$=1\text{e-}3$ & 200 epochs fixed endpoint, 3 seeds \\
TinyStories 0.9M (base) & $(4096, 128)$ & $(112, 3, 4)$ & $(0.50, 0.0, 0.25, 0.05)$, $W=0$, $w_{p,m}$ & Shared prototypes, LR$=3\text{e-}3$, wd$=10^{-4}$ & 5M tokens, bs$=8$, 3 seeds \\
\bottomrule
\end{tabular}%
}
\vspace{2pt}
\begin{flushleft}
\footnotesize$^\star$For $(S^2)^{40}$, $D = 40 \times 3 = 120$ (4 heads of dim 30), with feed-forward width adjusted so $N_{\mathrm{MobiusPDN}} \le N_{\mathrm{TF}}$ against the $D=128$ RoPE Transformer.
\end{flushleft}
\end{table}

\renewcommand{\thetable}{B\arabic{table}}
\renewcommand{\theHtable}{B\arabic{table}}
\setcounter{table}{0}

\section{Complete Fine-Grained Experimental Metrics}
\label{app:metrics}

Tables~\ref{tab:ablation_full}, \ref{tab:spectrum_full}, and~\ref{tab:mad_ts} report full auxiliary metrics (TV, NLL, Top-1, ECE, Brier score, optimal learning rate, utilization, equal-width masking, throughput, and supplementary baselines) corresponding to Tables~\ref{tab:ablation}, \ref{tab:spectrum}, and~\ref{tab:overview}.

\begin{table}[htbp]
\centering
\caption{Full test metrics for the mechanism ablation study on \texttt{dyn\_bayes\_16} and \texttt{noisy\_fuzzy\_recall} (3-seed mean $\pm$ SD).}
\label{tab:ablation_full}
\resizebox{\textwidth}{!}{%
\begin{tabular}{@{}lccccccc@{}}
\toprule
Task \& configuration & Best LR & TEST TV ($\downarrow$) & TEST NLL ($\downarrow$) & TEST Top-1 ($\uparrow$) & ECE ($\downarrow$) & Brier ($\downarrow$) & $\rho_{\mathrm{pos}}(r, H^*)$ \\
\midrule
\multicolumn{8}{@{}l}{\textbf{\texttt{dyn\_bayes\_16}} (Exact Bayes reference: $\mathrm{NLL}=1.5472$, $\mathrm{Top\text{-}1}=55.74\%$)} \\
\quad \textbf{MobiusPDN (main)} & 0.001 & 0.0666 $\pm$ 0.0132 & 1.5734 $\pm$ 0.0094 & 54.98 $\pm$ 0.27\% & 0.0081 $\pm$ 0.0010 & 0.5999 $\pm$ 0.0032 & 0.2326 $\pm$ 0.0522 \\
\quad \texttt{w/o shared W} ($W=0$) & 0.0005 & 0.0668 $\pm$ 0.0105 & 1.5736 $\pm$ 0.0092 & 54.99 $\pm$ 0.26\% & 0.0094 $\pm$ 0.0020 & 0.5996 $\pm$ 0.0025 & 0.0611 $\pm$ 0.0408 \\
\quad \texttt{Flat-ball pullback} & 0.0005 & 0.0614 $\pm$ 0.0080 & 1.5688 $\pm$ 0.0046 & 55.11 $\pm$ 0.15\% & 0.0094 $\pm$ 0.0019 & 0.5984 $\pm$ 0.0018 & 0.0323 $\pm$ 0.0368 \\
\quad \texttt{Fixed radius} ($r \equiv 0.50$) & 0.0005 & 0.0676 $\pm$ 0.0012 & 1.5740 $\pm$ 0.0008 & 54.88 $\pm$ 0.04\% & 0.0074 $\pm$ 0.0011 & 0.6011 $\pm$ 0.0002 & 0.0000 $\pm$ 0.0000 \\
\quad RoPE Transformer (baseline) & 0.0005 & 0.5058 $\pm$ 0.0369 & 2.3411 $\pm$ 0.0655 & 23.52 $\pm$ 3.83\% & 0.0038 $\pm$ 0.0022 & 0.8584 $\pm$ 0.0254 & 0.1012 $\pm$ 0.0418 \\
\midrule
\multicolumn{8}{@{}l}{\textbf{\texttt{noisy\_fuzzy\_recall}} (Exact Bayes reference: $\mathrm{NLL}=1.3160$, $\mathrm{Top\text{-}1}=67.62\%$)} \\
\quad \textbf{MobiusPDN (main)} & 0.0005 & 0.0620 $\pm$ 0.0074 & 1.3466 $\pm$ 0.0057 & 67.64 $\pm$ 0.11\% & 0.0260 $\pm$ 0.0041 & 0.3927 $\pm$ 0.0014 & 0.5137 $\pm$ 0.0088 \\
\quad \texttt{w/o shared W} ($W=0$) & 0.001 & 0.0846 $\pm$ 0.0221 & 1.3760 $\pm$ 0.0271 & 67.60 $\pm$ 0.10\% & 0.0207 $\pm$ 0.0072 & 0.4005 $\pm$ 0.0069 & 0.3343 $\pm$ 0.1844 \\
\quad \texttt{Flat-ball pullback} & 0.001 & 0.0480 $\pm$ 0.0019 & 1.3369 $\pm$ 0.0021 & 67.65 $\pm$ 0.11\% & 0.0251 $\pm$ 0.0031 & 0.3900 $\pm$ 0.0006 & 0.5518 $\pm$ 0.0263 \\
\quad \texttt{Fixed radius} ($r \equiv 0.50$) & 0.0005 & 0.7590 $\pm$ 0.0006 & 3.1507 $\pm$ 0.0034 & 11.79 $\pm$ 0.07\% & 0.0174 $\pm$ 0.0036 & 0.9376 $\pm$ 0.0004 & 0.0000 $\pm$ 0.0000 \\
\quad RoPE Transformer (baseline) & 0.0005 & 0.7609 $\pm$ 0.0001 & 3.1473 $\pm$ 0.0008 & 11.80 $\pm$ 0.04\% & 0.0107 $\pm$ 0.0001 & 0.9369 $\pm$ 0.0001 & 0.0548 $\pm$ 0.0040 \\
\bottomrule
\end{tabular}%
}
\end{table}

\begin{table}[htbp]
\centering
\caption{Supplementary fine-grained metrics for the 7-point multi-sphere factorization spectrum (utilization, 25\% equal-width masking, calibration, and throughput).}
\label{tab:spectrum_full}
\resizebox{\textwidth}{!}{%
\begin{tabular}{@{}lcccccc@{}}
\toprule
Manifold $(S^{d-1})^M$ & \makecell{Recall\\TV / ECE / OOD ECE} & \makecell{Recall 25\% mask\\$\Delta$KL / tok/s} & \makecell{Changepoint\\Top-1 / ECE / OOD NLL} & \makecell{Changepoint 25\% mask\\$\Delta$KL / SwapKL} & \makecell{Utilization $N_{\mathrm{eff}}/M$\\(rec.\ / chg.)} & \makecell{Pop.\ cosine\\(rec.\ / chg.)} \\
\midrule
$(S^{127})^1$ & 0.0600 / 0.0264 / 0.0965 & N/A / 75.6k & 42.98\% / 0.0087 / 2.287 & N/A / 0.4091 & 100\% / 100\% & $+0.000$ / $+0.000$ \\
$(S^{31})^4$ & 0.0620 / 0.0260 / 0.1008 & 0.1238 / 92.1k & 54.98\% / 0.0081 / 2.122 & 0.1151 / 0.0426 & 100\% / 100\% & $-0.023$ / $-0.019$ \\
$(S^{15})^8$ & 0.0631 / 0.0250 / 0.1032 & \textbf{0.0844} / \textbf{93.0k} & 55.15\% / 0.0081 / 2.119 & 0.1043 / 0.0332 & 100\% / 100\% & $-0.008$ / $-0.023$ \\
$(S^7)^{16}$ & 0.0636 / 0.0255 / 0.0969 & 0.1719 / 91.4k & 55.05\% / 0.0069 / 2.124 & 0.0867 / 0.0363 & 100\% / 100\% & $-0.011$ / $-0.022$ \\
$(S^3)^{32}$ & \textbf{0.0511} / 0.0211 / 0.0980 & 0.1682 / 83.9k & 55.01\% / 0.0068 / 2.125 & 0.0679 / 0.0366 & 100\% / 100\% & $-0.014$ / $-0.001$ \\
$(S^2)^{40}$ & 0.0718 / \textbf{0.0205 / 0.0891} & 0.1498 / 74.6k & 55.17\% / 0.0076 / 2.119 & 0.0666 / 0.0327 & 100\% / 100\% & $+0.007$ / $-0.007$ \\
$(S^1)^{64}$ & 0.0649 / 0.0220 / 0.0978 & 0.1492 / 67.8k & \textbf{55.20\%} / 0.0070 / \textbf{2.117} & \textbf{0.0634 / 0.0322} & 100\% / 99\% & $-0.005$ / $+0.003$ \\
\bottomrule
\end{tabular}%
}
\end{table}

\begin{table}[htbp]
\centering
\caption{Supplementary 3-seed blind test details for MAD \texttt{fuzzy} recall and TinyStories 0.9M (mean $\pm$ SD).}
\label{tab:mad_ts}
\resizebox{\textwidth}{!}{%
\begin{tabular}{@{}lccl@{}}
\toprule
Public benchmark (test scale) & Spherical M{\"o}bius density & Matched Transformer & Additional controls \& notes \\
\midrule
MAD \texttt{fuzzy} (5,000 held-out, 251k) & \makecell{NLL 0.13177 $\pm$ 0.01188\\Acc.\ 99.44 $\pm$ 0.19\%} & \makecell{NLL 0.41610 $\pm$ 0.01544\\Acc.\ 97.92 $\pm$ 0.39\%} & Matched-init flat-ball: $0.12943 \pm 0.00866$ (Acc.\ 99.25\%) \\
\addlinespace[3pt]
TinyStories 0.9M (54.5k test tokens) & \makecell{PPL 18.73 $\pm$ 0.09\\NLL 2.9302 $\pm$ 0.0048} & \makecell{PPL 19.23 $\pm$ 0.80\\NLL 2.9561 $\pm$ 0.0410} & Untied reference TF: $18.39 \pm 0.12$ (NLL $2.9120 \pm 0.0063$) \\
\bottomrule
\end{tabular}%
}
\end{table}

\clearpage
\renewcommand{\theequation}{C.\arabic{equation}}
\renewcommand{\theHequation}{C.\arabic{equation}}
\setcounter{equation}{0}

\section{Mathematical Definitions of the Exact-Bayes Benchmarks}
\label{app:benchmarks}

Both statistical inference benchmarks use deterministic random seeds and verify exact zero sequence overlap across train, validation, test, and OOD splits via per-sequence SHA-256 hashes. Training uses standard cross-entropy on hard sampled tokens at query positions only, while evaluation compares the full-vocabulary Softmax distribution $\hat{p}(\cdot \mid x)$ restricted to the value subset $\mathcal{V}_{\mathrm{val}}$ ($|\mathcal{V}_{\mathrm{val}}| = C$) against the exact Bayes posterior $q^* \in \Delta^{C-1}$ without renormalizing over values:
\begin{equation}
  D_{\mathrm{KL}}\bigl(q^* \,\|\, \hat{p}\bigr) = \sum_{v \in \mathcal{V}_{\mathrm{val}}} q^*(v)\log\frac{q^*(v)}{\hat{p}(v)}, \qquad
  \mathrm{TV}\bigl(q^*, \hat{p}\bigr) = \frac{1}{2}\!\left(\sum_{v \in \mathcal{V}_{\mathrm{val}}} \bigl|q^*(v) - \hat{p}(v)\bigr| + \hat{p}_{\mathrm{non\text{-}val}}\right),
  \label{eq:app_eval_div}
\end{equation}
where $\hat{p}_{\mathrm{non\text{-}val}} = 1 - \sum_{v \in \mathcal{V}_{\mathrm{val}}}\hat{p}(v)$ directly penalizes any probability mass leaked to non-value tokens.

\subsection{Time-Varying Changepoint Bayes Benchmark (\texttt{dyn\_bayes\_16})}

\paragraph{Vocabulary, sequence layout, and splits.}
The vocabulary has size $V = 32$, partitioned into $K_{\mathrm{voc}} = 16$ keys $\{0,\dots,15\}$ and $C = 16$ values $\{16,\dots,31\}$. Each sequence has length $P = 128$, consisting of $T = 64$ interleaved key--value pairs $(k_1, v_1, \dots, k_{64}, v_{64})$. Supervision and evaluation occur at the $64$ even positions ($k_t \mapsto v_t$). Split sizes are $96{,}000$ training sequences ($6.14\mathrm{M}$ unique queries), $2{,}048$ validation sequences ($131{,}072$ queries), $4{,}096$ test sequences ($262{,}144$ queries), and $2{,}048$ OOD sequences ($131{,}072$ queries).

\paragraph{Generative process.}
For each sequence, we sample $K_{\mathrm{act}} = 6$ distinct active keys uniformly without replacement from the $16$ keys and draw an initial categorical distribution $\theta_j^{(0)} \sim \mathrm{Dirichlet}(\alpha \mathbf{1}_C)$ with symmetric concentration $\alpha = 0.04$ for each active key $j \in \{1,\dots,6\}$. At each pair index $t = 1,\dots,64$:
\begin{enumerate}
  \item Select an active key index $j_t \sim \mathrm{Uniform}\{1,\dots,6\}$.
  \item If key $j_t$ has already appeared earlier in the sequence, trigger a changepoint independently with probability $p_{\mathrm{chg}} = 0.07$ ($p_{\mathrm{chg}}^{\mathrm{OOD}} = 0.25$ on the OOD split), resampling $\theta_{j_t} \sim \mathrm{Dirichlet}(\alpha \mathbf{1}_C)$; otherwise keep $\theta_{j_t}$ unchanged.
  \item Emit $k_t$ followed by $v_t \sim \mathrm{Categorical}(\theta_{j_t})$.
\end{enumerate}

\paragraph{Exact Bayes posterior (Adams--MacKay BOCPD recursion).}
Let $o_1, \dots, o_n$ denote the $n$ prior values observed for key $k_t$ before step $t$. If $n = 0$, $q^*(v \mid \emptyset) = 1/C$. For $n \ge 1$, the posterior over the current regime run length $r_n \in \{1,\dots,n\}$ is initialized at $P(r_1 = 1 \mid o_1) = 1$ and updated for $i = 1,\dots,n-1$ by
\begin{align}
  P(r_{i+1} = 1 \mid o_{1:i+1}) &\propto \frac{p_{\mathrm{chg}}}{C}, \nonumber\\
  P(r_{i+1} = r + 1 \mid o_{1:i+1}) &\propto (1 - p_{\mathrm{chg}})\,P(r_i = r \mid o_{1:i})\,\frac{N_{i,r}(o_{i+1}) + \alpha}{r + C\alpha},
  \label{eq:bocpd_rec}
\end{align}
where $N_{i,r}(v) = \sum_{u=i-r+1}^{i}\mathbb{I}[o_u = v]$ is the count of value $v$ over the most recent $r$ observations of that key. The exact one-step predictive posterior is
\begin{equation}
  q^*(v \mid o_{1:n}) = \frac{p_{\mathrm{chg}}}{C} + (1 - p_{\mathrm{chg}})\sum_{r=1}^{n} P(r_n = r \mid o_{1:n})\,\frac{N_{n,r}(v) + \alpha}{r + C\alpha},
  \label{eq:bocpd_post}
\end{equation}
which agrees with brute-force marginalization over all $2^{n-1}$ changepoint histories to machine precision ($< 10^{-15}$).

\paragraph{Causal Query-Swap intervention.}
On the first $2{,}048$ test sequences, we keep the first $63$ key--value pairs fixed and replace the final query key $k_{64}$ with the active key $k'_{64} \ne k_{64}$ that maximizes $\frac{1}{2}\|q^*(\cdot \mid \mathrm{hist}(k'_{64})) - q^*(\cdot \mid \mathrm{hist}(k_{64}))\|_1$. $\mathrm{SwapKL}$ measures Eq.~\eqref{eq:app_eval_div} between $q^*(\cdot \mid \mathrm{hist}(k'_{64}))$ and the model prediction on the swapped sequence.

\subsection{Noisy Fuzzy Recall and Conflict Detection Benchmark (\texttt{noisy\_fuzzy\_recall})}

\paragraph{Vocabulary, sequence layout, and splits.}
The vocabulary has size $V = 145$: $K = 48$ keys $\{0,\dots,47\}$, $C = 48$ values $\{48,\dots,95\}$, $48$ distractor noise tokens $\{96,\dots,143\}$, and $1$ query delimiter $\langle\mathrm{Q}\rangle$ (token $144$). Each sequence has length $P = 128$, composed of a $104$-token context prefix followed by $12$ query pairs $(\langle\mathrm{Q}\rangle, k_q)$ ($24$ tokens). Supervision and evaluation occur solely at the $12$ query-key positions. Split sizes are $128{,}000$ training sequences ($1.54\mathrm{M}$ queries), $2{,}048$ validation ($24{,}576$ queries), $4{,}096$ test ($49{,}152$ queries), and $2{,}048$ OOD ($24{,}576$ queries).

\paragraph{Generative process.}
Per sequence, we sample $M_{\mathrm{act}} = 10$ active keys and $2$ unseen query keys disjointly ($8$ active and $4$ unseen on OOD) and assign each active key $k$ a latent ground-truth value $v^*(k) \sim \mathrm{Uniform}\{0,\dots,C-1\}$. For each active key $k$, its transmission count $m_k$ is drawn from $\{1, 1, 2, 2, 3, 4\}$ uniformly (so $m_k \in \{1,2\}$ with probability $1/3$ each, and $m_k \in \{3,4\}$ with probability $1/6$ each). Each transmission receives a fuzzy key-span length $\ell \in \{1, 2, 3\}$ with probabilities $(0.5, 0.3, 0.2)$ (rejection-sampled so total block tokens $\le 80$, guaranteeing at least $24$ noise tokens) and passes $v^*(k)$ through a $C$-ary symmetric noise channel with error rate $\eta = 0.25$ ($\eta_{\mathrm{OOD}} = 0.50$):
\begin{equation}
  P(v_{\mathrm{obs}} = v \mid v^*(k)) = \begin{cases} 1 - \eta, & v = v^*(k), \\ \dfrac{\eta}{C - 1}, & v \ne v^*(k), \end{cases}
  \label{eq:sym_channel}
\end{equation}
producing the observation block $(k,\dots,k, v_{\mathrm{obs}})$ of length $\ell + 1$. The remaining context positions up to $104$ are filled with i.i.d.\ uniform noise tokens; all observation blocks and single noise tokens are randomly permuted into the $104$-token context, followed by the $12$ shuffled query pairs $(\langle\mathrm{Q}\rangle, k_q)$ covering all active and unseen keys (target tokens are $v^*(k_q)$ for active keys and uniform random values for unseen keys).

\paragraph{Exact Bayes posterior and evidence strata.}
Let $n_k(v)$ count how many times value $v$ appeared in an observation block for key $k$ in the context, and $n_k = \sum_{v=0}^{C-1} n_k(v)$. Under the uniform prior and Eq.~\eqref{eq:sym_channel}, the exact posterior is $q^*(v \mid \emptyset) = 1/C$ for unseen keys ($n_k = 0$), and for observed keys ($n_k \ge 1$),
\begin{equation}
  q^*(v \mid \{n_k(\cdot)\}) = \frac{\exp\!\bigl(\lambda_\eta\, n_k(v)\bigr)}{\sum_{u=0}^{C-1} \exp\!\bigl(\lambda_\eta\, n_k(u)\bigr)}, \qquad
  \lambda_\eta = \log\!\left(\frac{(1 - \eta)(C - 1)}{\eta}\right).
  \label{eq:nfr_post}
\end{equation}
Queries partition strictly into four disjoint strata: unseen keys (\texttt{ev0}: $n_k = 0$), single observation (\texttt{ev1}: $n_k = 1$), consistent multiple observations (\texttt{cons}: $n_k \ge 2$ and $|\{v : n_k(v) > 0\}| = 1$), and conflicting observations (\texttt{conflict}: $n_k \ge 2$ and $|\{v : n_k(v) > 0\}| \ge 2$).

\end{document}